\documentclass[reqno]{amsart}
\usepackage{amsmath,amssymb,amsthm}
\usepackage[left=3.5cm,right=3.5cm,top=2.8cm,bottom=2.5cm]{geometry}
\usepackage[colorlinks,linkcolor=blue,breaklinks=true,urlcolor=blue,citecolor=blue,anchorcolor=blue,pagebackref]{hyperref}
\hypersetup{pdftitle={The verification of the Streets-Tian conjecture},
  pdfauthor={Shuwen Chen and Fangyang Zheng}}

\makeatletter
\@ifundefined{subjclassname@2020}{%
  \@namedef{subjclassname@2020}{\textup{2020} Mathematics Subject Classification}}{}
\makeatother

\newtheorem{theorem}{Theorem}
\newtheorem{lemma}{Lemma}
\newtheorem{corollary}[theorem]{Corollary}
\newtheorem{remark}{Remark}
\newtheorem{proposition}{Proposition}
\newtheorem{conjecture}{Conjecture}

\renewcommand*\backref[1]{}
\renewcommand*\backrefalt[4]{ \ifcase #1 \or (cited on page #2) \else (cited on pages #2) \fi}

\newcommand{\tr}{\mathrm{tr}}
\newcommand{\re}{\mathrm{Re}}
\newcommand{\vs}{\vspace{0.5cm}}
\newcommand{\vsv}{\vspace{0.12cm}}

\newcommand{\dbar}{\overline{\partial}}
\newcommand{\ddbar}{\sqrt{-1}\partial\overline{\partial}}
\allowdisplaybreaks[1]
\begin{document}

\title[The verification of the Streets-Tian conjecture]{The verification of the Streets-Tian conjecture}

\author{Shuwen Chen}
\address{Shuwen Chen. School of Mathematical Sciences, Chongqing Normal University, Chongqing 401331, China}
\email{{3153017458@qq.com}}\thanks{Zheng is the corresponding author and is partially supported by National Natural Science Foundation of China
with the grant No. 12471039 and 12626201.}

\author{Fangyang Zheng}
\address{Fangyang Zheng. School of Mathematical Sciences, Chongqing Normal University, Chongqing 401331, China}
\email{20190045@cqnu.edu.cn; franciszheng@yahoo.com} \thanks{}


\begin{abstract}
Let $M^n$ be a compact complex manifold with a pluriclosed metric $g_0$ and associated $(1,1)$-form $\omega_0$. In this article, we show that $M^n$ admits a K\"ahler metric if and only if all the smooth positive forms in the Aeppli class of $\omega_0$ have uniformly bounded mass with respect to a fixed Hermitian metric. It is also equivalent to the condition that the volumes of all these forms are uniformly bounded. As an application, we confirm the Streets-Tian Conjecture in all dimensions, which states that a compact complex manifold admitting a Hermitian-symplectic metric must be K\"ahlerian (i.e., admitting a K\"ahler metric). Here a Hermitian-symplectic metric means a Hermitian metric whose fundamental form is the $(1,1)$-part of a closed real $2$-form. The proof is based on the variational method that we developed in our earlier work on the Fino-Vezzoni Conjecture. Here the background Hermitian metric need not be balanced, and the main new difficulty is to control the terms involving \mbox{its torsion $1$-form}.
\end{abstract}

\maketitle

\tableofcontents

\section{Introduction}\label{intro}

Let $M^n$ be a compact complex manifold. A Hermitian metric $g$ on $M^n$, with K\"ahler form $\omega$, is said to be {\em pluriclosed} (or {\em SKT}) if $\partial \dbar \omega =0$. In \cite{ST}, Streets and Tian introduced the notion of {\em Hermitian-symplectic metric,} which is a Hermitian metric $g$ whose K\"ahler form $\omega$ is the $(1,1)$-part of a closed $2$-form. In other words, there exists a global $(2,0)$-form $\alpha$ on $M^n$ so that
$$ \Omega = \alpha + \omega + \overline{\alpha} $$
is closed. Such an $\Omega$ is a symplectic form satisfying $\Omega (x,Jx)>0$ for any non-zero tangent vector $x$, where $J$ is the complex structure of $M^n$. So a Hermitian-symplectic structure is the same as a {\em symplectic structure taming} $J$ (\cite{EFV}). By looking at the $(2,1)$-part of $d\Omega =0$ we get $\partial \omega = -\dbar \alpha$, hence $\partial \dbar \omega =0$. Namely, any Hermitian-symplectic metric is pluriclosed. The following conjecture was raised by Streets and Tian (\cite[Question 1.7]{ST}):

\begin{conjecture}[{\bf Streets-Tian \cite{ST}}] \label{conj1}
If a compact complex manifold admits a Hermitian-symplectic metric, then it must admit a K\"ahler metric.
\end{conjecture}

By a theorem of Sullivan \cite{Sullivan} (see also \cite[Theorem~1.1]{DP}), $M^n$ admits a Hermitian-symplectic metric if and only if there is no nonzero positive $(n-1,n-1)$-current which is $d$-exact. By a theorem of Harvey and Lawson \cite{HL}, $M^n$ is K\"ahlerian if and only if there is no nonzero positive $(n-1,n-1)$-current which is the $(n-1,n-1)$-part of a $d$-exact current.

In complex dimension $2$ the conjecture is known to be true (\cite[Proposition 1.6]{ST}, \cite{LiZhang}). In higher dimensions it has been confirmed in a number of special cases. Verbitsky \cite{Verbitsky} proved the conjecture for twistor spaces of compact anti-self-dual Riemannian four-manifolds, and Chiose \cite{Chiose} proved it for manifolds in Fujiki's class ${\mathcal C}$, namely, compact complex manifolds bimeromorphic to compact K\"ahler manifolds. It is also known for an important class of non-K\"ahler Calabi-Yau threefolds by the work of Fu, Li, and Yau \cite{FuLiYau}, and for Vaisman manifolds by the work of Angella and Otiman \cite{AOt}. Guo and Zheng \cite{GZ} proved it for Chern K\"ahler-like manifolds and for non-balanced Bismut torsion parallel manifolds.

For compact quotients of Lie groups by discrete subgroups, equipped with left-invariant complex structures, the conjecture can be reduced to a question on the Lie algebra by the averaging trick of Fino and Grantcharov \cite{FG, EFV}. In this direction, it was proved by Enrietti, Fino, and Vezzoni \cite{EFV} for nilmanifolds (see also \cite{AN} for a supplement), by Fino, Kasuya, and Vezzoni \cite{FKV} for several types of solvmanifolds, by Fino and Kasuya \cite{FK} for completely solvable groups, and by Fino and Paradiso \cite{FP4} for almost abelian groups. For quotients of ${\mathbb C}\ltimes_{\varphi}{\mathbb C}^{n-1}$ with a complex structure of splitting type, Angella, Otal, Ugarte and Villacampa \cite[Proposition~2.2]{AOUV} proved that the quotient is K\"ahlerian if it admits a pluriclosed metric. When the Lie algebra has an abelian ideal of codimension $2$, Guo and Zheng \cite{GZ} treated the $J$-invariant case and Cao and the second named author \cite{CaoZ} the remaining case. In \cite{CZ2} we proved the conjecture for $2$-step solvmanifolds. More recently, Cao and the first named author \cite{CC} proved the conjecture for compact discrete quotients of homogeneous complex manifolds with compact isotropy, when the transitive group is connected and unimodular.

Using Gauduchon classes, Ren and Tang \cite[Corollary~1.3]{RT} showed that in dimension $3$ the Aeppli class of any Hermitian-symplectic metric contains a K\"ahler form.

A closely related question is the {\em Fino-Vezzoni Conjecture} (\cite{FV15, FV16}), which states that a compact complex manifold admitting both a balanced metric and a pluriclosed metric must be K\"ahlerian. Here a Hermitian metric $g$ is said to be {\em balanced} if $d(\omega^{n-1})=0$. In \cite{CZ} we proved this conjecture in all dimensions by a variational method. The purpose of the present article is to show that this method works under a much weaker assumption, which is satisfied by all manifolds with Hermitian-symplectic metrics.

To state the result, let us fix some notations. Let $g_0$ be a pluriclosed metric on $M^n$ with K\"ahler form $\omega_0$. Consider the set
\begin{equation*}
{\mathcal H} = \{ \, \omega_0 + (da)^{1,1} > 0 \, \mid \, a \ \mbox{is a smooth real $1$-form on} \ M^n \}
\end{equation*}
of all positive smooth forms in the Aeppli class of $\omega_0$. For a Hermitian metric $g$ with K\"ahler form $\omega_g$, we will simply write $g\in {\mathcal H}$ when $\omega_g\in {\mathcal H}$. Since $(da)^{1,1} = \partial a^{0,1} + \dbar a^{1,0}$, any $g\in {\mathcal H}$ is pluriclosed. Now let $h$ be any Hermitian metric on $M^n$, with K\"ahler form $\omega_h$. Multiplying $h$ by a positive constant if necessary, we will always assume that $\int_M\omega_h^n=1$. Let us write
\begin{equation*}
\Lambda_h = \sup_{g\in {\mathcal H}} \int_M (\tr_hg)\,\omega_h^n , \ \ \ \ \ \ \ V = \sup_{g\in {\mathcal H}} \int_M \omega_g^n .
\end{equation*}
Both are allowed to be $+\infty$. Since any two Hermitian metrics on the compact manifold $M^n$ are uniformly equivalent to each other, whether $\Lambda_h$ is finite or not does not depend on the choice of $h$. The main result of this article is the following:

\begin{theorem} \label{thm1}
Let $M^n$ be a connected compact complex manifold with $n\geq 2$, and $g_0$ be a pluriclosed metric on $M^n$. Then the following conditions are equivalent:
\begin{enumerate}
\item $\Lambda_h < \infty$ for some (hence any) Hermitian metric $h$ on $M^n$.
\item $V < \infty$.
\item $M^n$ admits a K\"ahler metric.
\end{enumerate}
\end{theorem}

Note that (i) and (ii) are conditions on the Aeppli class of a single pluriclosed metric $g_0$, while (iii) is a condition on the complex manifold $M^n$ only. So if one of (i) and (ii) holds for one pluriclosed metric, then both of them hold for all pluriclosed metrics on $M^n$. In (i) and (ii) the bounds are required on the whole of ${\mathcal H}$. If we restrict the supremum defining $V$ to positive forms $\omega_0+\ddbar f$ with $f$ smooth and real, we get the upper volume $v_+(\omega_0)$ of Guedj and Lu \cite[Definition~3.1]{GL}. When $n=3$, Angella, Guedj and Lu \cite[Theorem~B]{AGL} proved that $v_+(\omega_0)$ is finite for any pluriclosed metric $\omega_0$. To see the difference between the two bounds, take a Gauduchon metric $g_0$ on a compact connected non-K\"ahler surface. Then $\omega_0$ is pluriclosed, so $v_+(\omega_0)=\int_M\omega_0^2$ by Stokes' theorem, while $V=\infty$ by Theorem~\ref{thm1}.

In connection with (ii), Dinew and Popovici \cite{DP} introduced a nonnegative functional on the set of Hermitian-symplectic metrics in a fixed Aeppli class. In dimension $3$, they showed that its critical points are precisely the K\"ahler metrics in the class, and that minimizing it is equivalent to maximizing the volume \cite[Theorem~1.4 and Corollary~3.7]{DP}.

Condition (ii) is easy to check when $g_0$ is Hermitian-symplectic. Suppose $\Omega_0=\alpha_0+\omega_0+\overline{\alpha_0}$ is closed, where $\alpha_0$ is a $(2,0)$-form. If $\omega_g=\omega_0+(da)^{1,1}$ is in ${\mathcal H}$, then $\Omega_0+da$ is a closed $2$-form whose $(1,1)$-part is $\omega_g$, and we will see in \S\ref{sec7} that
$$ \int_M\omega_g^n \, \leq \, \int_M (\Omega_0+da)^n \, = \, \int_M \Omega_0^n . $$
The right hand side is independent of $g$, so $V<\infty$. Therefore, as a consequence of Theorem \ref{thm1}, we obtain:

\begin{corollary} \label{cor2}
Streets-Tian Conjecture holds in all dimensions. That is, if a compact complex manifold $M^n$ admits a Hermitian-symplectic metric, then $M^n$ admits a K\"ahler metric.
\end{corollary}

Combining Corollary~\ref{cor2} with Lemma~2.1 of Streets \cite{StreetsK}, we see that the Aeppli class of every pluriclosed metric on such a manifold contains a K\"ahler form. Moreover, by \cite[Theorem~1.1]{StreetsK}, the maximal existence time of the pluriclosed flow starting from any such metric is determined by the positive Aeppli cone, as conjectured by Streets and Tian \cite[Conjecture~5.2]{STreg}. If in addition $c_1(M)=0$ in $H^2(M,{\mathbb R})$, the flow exists for all time and converges smoothly to the unique Ricci-flat K\"ahler metric in the Aeppli class of the initial metric \cite[Theorem~1.3]{StreetsK}.

\begin{remark} \label{remark1}
If $M^n$ admits a balanced metric, then Stokes' theorem implies that $\Lambda_h<\infty$ for any pluriclosed metric $g_0$ on $M^n$ (see Lemma \ref{lemma3} below). So the Fino-Vezzoni Conjecture, which was proved in \cite{CZ}, is also a special case of Theorem \ref{thm1}.
\end{remark}

\vspace{0.2cm}

\noindent {\bf Idea of the proof.} Next let us explain the main ideas. The implications (ii) $\Rightarrow$ (i) and (iii) $\Rightarrow$ (i) are elementary and will be given in \S\ref{sec2}. The main part of this article is to prove (i) $\Rightarrow$ (iii), and (ii) will be obtained along the way. So let us assume that $\Lambda_h<\infty$. Following \cite{CZ}, for any smooth positive volume form $\mu$ on $M^n$ with $\int_M\mu=1$, we consider the functional
\begin{equation} \label{functional}
E_{\mu}(g) = \int_M \Big( \log \frac{\omega_g^n}{\mu}\Big) \,\mu , \ \ \ \ \ \ g\in {\mathcal H},
\end{equation}
and write $\sup E_{\mu}$ for its supremum on ${\mathcal H}$. Denote by $T$ the torsion tensor of the Chern connection of $g$, and by $\eta$ Gauduchon's torsion $1$-form. Starting from any $g\in {\mathcal H}$, there is a natural curve $g(t)$ in ${\mathcal H}$, given by a twisted version of the pluriclosed flow of Streets and Tian \cite{ST}, along which
\begin{equation} \label{introvariation}
\frac{d}{dt} E_{\mu}(g(t)) = \int_M \Big( \frac{1}{2} |T|^2_g + \Big| \eta + \partial \log \frac{\omega_g^n}{\mu}\Big|^2_g \Big) \, \mu \ \geq 0.
\end{equation}
If we run the flow from a metric $g(0)$ with $\sup E_{\mu}-E_{\mu}(g(0))$ small compared with the length of the time interval, then the average of the right hand side of (\ref{introvariation}) in time is small. So it is small at some time $t$, and one expects $g(t)$ to be close to being K\"ahler. Of course there is no reason for a smooth maximum of $E_{\mu}$ to exist in general, and we will have to work with sequences of nearly maximizing metrics.

In \cite{CZ}, $h$ was a balanced metric, and it was used in two ways. First of all, it gives us a bound on the integral of $\tr_hg$ for all $g\in {\mathcal H}$. Secondly, its torsion $1$-form is zero, which simplifies the integration by parts. For instance, the Laplacian $\Delta_h$ is self-adjoint with respect to the volume form $\omega_h^n$. Here the first one is our assumption $\Lambda_h<\infty$, but we no longer have the second one. For a general Hermitian metric $h$, the integration by parts will produce terms involving the torsion of $h$, and we will have to control them uniformly when the volume form $\mu$ varies. This is the main difficulty here. The proof consists of three parts.

\vsv

{\em Part 1: a fixed $\mu$.} Although we do not know a priori whether $E_{\mu}$ attains its supremum on ${\mathcal H}$, the dual problem always has a solution, which is a positive measure with values in Hermitian matrices. Its absolutely continuous part gives us a measurable metric $\hat{g}$, and any maximizing sequence of $E_{\mu}$ converges to $\hat{g}$ in measure. By running the flow for a suitable amount of time, we can show that the dual measure has no singular part, and that $\sup E_{\mu}=\log V$. In particular $V$ is finite, and (i) $\Rightarrow$ (ii) is proved. The key is a short-time estimate (Proposition \ref{prop1}), in which the lower bound for the existence time depends on the initial metric only through the constant $\delta$ in $g(0)\geq \delta g_0$.\par The proof of this estimate in~\cite[\S4]{CZ} draws on the work of Streets~\cite{Streets} and Jordan and Streets~\cite{JS} on the evolution of the generalized metric under the pluriclosed flow. In this part only the first use of the balanced metric is needed, so the proofs in \cite{CZ} still work.

\vsv

{\em Part 2: the choice of $\mu$.} In (\ref{introvariation}) the norm of $T$ is taken with respect to $g$, which could be very large compared with the fixed metric $h$. To deal with it, write $\mu =w\,\omega_h^n$. We establish an estimate on the derivatives of $\log (1+\tr_hg)$, by comparing the variation of $E_{\mu}$ along a perturbed flow with a Chern-Lu type inequality. In carrying out the integration by parts, we replace $\Delta_h$ by a self-adjoint operator $L_h$, which differs from $\Delta_h$ by a first order term. The point is that with a suitable choice of the weight $v$, which is a slight modification of the quotient of $w$ by $1+\tr_hg$, we can control the extra terms involving the torsion $1$-form of $h$ without any a priori bound on the derivatives of $w$.

It remains to control the sign of the term ${\mathcal M}_w(\log w)$ in (\ref{fixed}). By a fixed point argument involving the heat semigroup of $L_h$, we choose a sequence of densities $w_j$ for which ${\mathcal M}_{w_j}(\log w_j)\leq 0$. We then choose a sequence of nearly maximizing metrics $g_j\in {\mathcal H}$ so that the corresponding functions $v_j$ converge in $L^2$ to a {\em positive constant.}

\vsv

{\em Part 3: the K\"ahler current.} By cutting off $\omega_{g_j}$ at the places where $g_j$ is large and then taking the limit, we get a closed positive $(1,1)$-current $P$, together with a lower bound on the integral of $P\wedge \Psi$, where $\Psi$ is any given nonnegative $(n-1,n-1)$-form satisfying $\omega_0\wedge \Psi=\omega_h^n$. By changing the background metric and scaling $\omega_0$, we obtain the lower bound $1/n$ for each strictly positive $\Psi$ normalized by $\int_M\omega_0\wedge\Psi=1$. A convexity argument then gives a single closed current $P\geq \omega_0/n$ with $\int_M P\wedge\omega_h^{n-1}\leq \Lambda_h/n$. After the proof of Proposition~\ref{prop8}, we show that the coefficient $1/n$ in the lower bound is sharp under this mass constraint. Such a $P$ is a K\"ahler current, so $M^n$ belongs to Fujiki's class ${\mathcal C}$ by the theorem of Demailly and P\u{a}un \cite{DemP}. Since $M^n$ admits a pluriclosed metric, it is K\"ahlerian by the theorem of Chiose \cite{Chiose}.

\vsv

The article is organized as follows. In \S\ref{sec2} we set up notations, collect some basic identities for pluriclosed metrics, and prove the easy implications in Theorem \ref{thm1}. In \S\ref{sec3} we carry out Part 1. The results there are adapted from \cite[\S\S3--6]{CZ}. We will state them in our setting, explain why they do not need $h$ to be balanced, and refer to \cite{CZ} for the details which are the same. Part 2 is carried out in \S\ref{sec4} and \S\ref{sec5}. In \S\ref{sec4} we establish the estimate for $\log (1+\tr_hg)$ for a general Hermitian metric $h$, and in \S\ref{sec5} we choose the densities $w_j$. In \S\ref{sec6} we construct the K\"ahler current and complete the proof of Theorem \ref{thm1}. Finally, in \S\ref{sec7} we prove Corollary \ref{cor2}. The readers who are mainly interested in the new part of the argument could take the statements in \S\ref{sec3} for granted in the first reading, and go directly to \S\ref{sec4}.

\section{Preliminaries}\label{sec2}

\subsection{Notations}

We follow the notations of \cite{GZ} and \cite{CZ}. Let $(M^n,g)$ be a Hermitian manifold. Denote by $\nabla$ the Chern connection of $g=\langle , \rangle $, and by $T$ and $R$ its torsion and curvature tensor, respectively. Let $e=\{ e_1, \ldots , e_n\}$ be a local unitary frame of type $(1,0)$ tangent vectors, with dual coframe $\varphi = \{ \varphi_1, \ldots , \varphi_n\}$. The components of $T$ and $R$ are given by
\begin{equation*}
T(e_i, \overline{e}_j)=0, \ \ \ \ T(e_i,e_k) = \sum_j T^j_{ik} e_j, \ \ \ \ R_{i\overline{j}k\overline{\ell}} = \langle R(e_i, \overline{e}_j)e_k, \, \overline{e}_{\ell} \rangle .
\end{equation*}
Clearly $T^j_{ik}=-T^j_{ki}$, and $g$ is K\"ahler if and only if $T=0$. We will write $|T|^2_g = \sum_{i,j,k} |T^j_{ik}|^2$. The K\"ahler form of $g$ is $\omega =\sqrt{-1}\sum_i \varphi_i \wedge \overline{\varphi}_i$, and {\em Gauduchon's torsion $1$-form} $\eta$ is given by
\begin{equation*}
\eta = \sum_i \eta_i \varphi_i, \ \ \ \ \ \eta_i = \sum_k T^k_{ki}, \ \ \ \ \ \partial (\omega^{n-1}) = - \eta \wedge \omega^{n-1}.
\end{equation*}
So $g$ is balanced if and only if $\eta =0$. Note also that $|\eta|^2_g\leq n|T|^2_g$ by the Cauchy-Schwarz inequality. We will use indices after comma to denote covariant derivatives with respect to $\nabla$.

When we need to take derivatives, we will use local holomorphic coordinates $(z_1, \ldots , z_n)$. We write $\partial_i=\frac{\partial}{\partial z_i}$, $\partial_{\overline{j}} = \frac{\partial}{\partial \overline{z}_j}$, and
$$ \omega = \sqrt{-1} \sum_{i,j} g_{i\overline{j}} \,dz_i\wedge d\overline{z}_j , \ \ \ \ \ \sum_{j} g^{i\overline{j}} g_{k\overline{j}} = \delta_{ik}. $$
So as matrices we have $(g^{i\overline{j}}) = \,^t\!(g_{i\overline{j}})^{-1}$. In such coordinates it is convenient to lower the upper index of the torsion, and write
\begin{equation} \label{Tlower}
T_{ik\overline{\ell}} = \sum_j T^j_{ik}\, g_{j\overline{\ell}} = \partial_i g_{k\overline{\ell}} - \partial_k g_{i\overline{\ell}} , \ \ \ \ \ \ \eta_i = \sum_{k,\ell} g^{k\overline{\ell}} \,T_{ki\overline{\ell}} .
\end{equation}
We will use the same letter $k$ for a Hermitian tensor $k=(k_{i\overline{j}})$ and for its associated real $(1,1)$-form $\sqrt{-1}\sum k_{i\overline{j}}dz_i\wedge d\overline{z}_j$, and write $\tr_g k = \sum g^{i\overline{j}}k_{i\overline{j}}$. For $(1,0)$-forms $\beta$, $\beta'$ and a function $f$, we write
$$ (\beta , \beta' )_g = \re \sum_{i,j} g^{i\overline{j}} \beta_i \overline{\beta'_j}, \ \ \ \ \ |\beta|^2_g = (\beta , \beta)_g, \ \ \ \ \ \Delta_g f = \sum_{i,j} g^{i\overline{j}} \partial_i \partial_{\overline{j}} f. $$

\subsection{Two lemmas}

The next lemma collects the consequences of the pluriclosedness that we will need. These are known results, so we omit the proof here.

\begin{lemma}[\cite{GZ, LiZ}] \label{lemma1}
Let $(M^n,g)$ be a Hermitian manifold. Then $g$ is pluriclosed if and only if under any local unitary frame it holds that
\begin{equation} \label{SKT}
\sum_{r} T^r_{ik} \overline{T^r_{j\ell }} \, = \, R_{i\overline{j}k\overline{\ell}} - R_{k\overline{j}i\overline{\ell}} + R_{k\overline{\ell}i\overline{j}} - R_{i\overline{\ell}k\overline{j}}
\end{equation}
for any $1\leq i,j,k,\ell \leq n$. In this case, we have
\begin{equation} \label{etatrace}
\sum_i \eta_{i,\overline{i}} = \frac{1}{2} |T|^2_g, \ \ \ \ \ \mbox{or equivalently,} \ \ \ \ \sum_{i,j} g^{i\overline{j}} \,\partial_{\overline{j}} \eta_i = \frac{1}{2}|T|^2_g .
\end{equation}
\end{lemma}

Next, let $\mu$ be a smooth positive volume form on $M^n$. Given a Hermitian metric $g$ on $M^n$, we will write
\begin{equation*}
F=\log \frac{\omega_g^n}{\mu} .
\end{equation*}
By the definition of $\eta$ we have $\partial (e^{-F}\omega_g^{n-1})=-(\eta +\partial F)\wedge e^{-F}\omega_g^{n-1}$. So the $(1,0)$-form $\eta +\partial F$ measures how far $e^{-F}\omega_g^{n-1}$ is from being closed. It appears whenever we integrate by parts with respect to $\mu$:

\begin{lemma}[{\cite[Lemma 2]{CZ}}]\label{lemma2}
On a compact Hermitian manifold $(M^n,g)$, for any smooth positive volume form $\mu$, smooth $(1,0)$-form $\beta$ and smooth real functions $f_1,f_2$, we have
\begin{eqnarray}
&& \int_M \re \Big( \sum_{i,j} g^{i\overline{j}} \partial_{\overline{j}}\beta_i \Big) \mu \, = \, \int_M (\beta , \eta +\partial F)_g \,\mu , \label{parts1} \\
&& \int_M f_1 \Delta_gf_2 \,\mu \, = \, - \int_M (\partial f_1, \partial f_2)_g \,\mu + \int_M f_1 (\partial f_2, \eta +\partial F)_g \, \mu . \label{parts2}
\end{eqnarray}
\end{lemma}

In particular, when $g=h$ and $\mu =\omega_h^n$, we have $F=0$, and $\eta +\partial F$ is just the torsion $1$-form of $h$, which will be denoted by $\eta^h$. It is zero if and only if $h$ is balanced.

\subsection{The easy implications in Theorem \ref{thm1}}

Now let us return to the pluriclosed metric $g_0$ and the set ${\mathcal H}$. Clearly ${\mathcal H}$ is convex. Also, for any $g\in {\mathcal H}$ we have
\begin{equation} \label{tracemass}
\int_M (\tr_hg)\,\omega_h^n = n\int_M\omega_g\wedge \omega_h^{n-1} .
\end{equation}

\begin{lemma} \label{lemma3}
Let $M^n$, $g_0$ and $h$ be as in Theorem \ref{thm1}. Then the following hold:
\begin{enumerate}
\item For any $g\in {\mathcal H}$ and any $0\leq k\leq n$, we have
\begin{equation} \label{mixed}
\binom{n}{k} \int_M \omega_g^k\wedge \omega_0^{n-k} \leq 2^nV .
\end{equation}
In particular, if $V<\infty$ then $\Lambda_h<\infty$.
\item If $M^n$ admits a balanced metric, then $\Lambda_h<\infty$.
\end{enumerate}
\end{lemma}

\begin{proof}
Since ${\mathcal H}$ is convex, we have $\frac{1}{2}(g+g_0)\in {\mathcal H}$. So the volume of this metric is at most $V$, or equivalently, $\int_M(\omega_g+\omega_0)^n\leq 2^nV$. Expanding the left hand side and noting that each term is nonnegative, we get (\ref{mixed}). Next, let $C$ be a constant with $\omega_h\leq C\omega_0$. By (\ref{tracemass}) and (\ref{mixed}) with $k=1$ we have
$$ \int_M (\tr_hg)\,\omega_h^n = n\int_M\omega_g\wedge \omega_h^{n-1} \leq nC^{n-1}\int_M\omega_g\wedge \omega_0^{n-1} \leq 2^nC^{n-1}V . $$
This proves part (i). For part (ii), let $h'$ be a balanced metric on $M^n$. Let $g\in {\mathcal H}$ with $\omega_g=\omega_0+(da)^{1,1}$. Since the $(2,0)$ and $(0,2)$ parts of $da$ have zero product with $\omega_{h'}^{n-1}$, and $\omega_{h'}^{n-1}$ is closed, we have $(da)^{1,1}\wedge \omega_{h'}^{n-1}=d(a\wedge \omega_{h'}^{n-1})$. So by Stokes' theorem we get
$$ \int_M\omega_g\wedge \omega_{h'}^{n-1} = \int_M\omega_0\wedge \omega_{h'}^{n-1} . $$
The right hand side is independent of $g$. Since $h'$ and $h$ are uniformly equivalent, by (\ref{tracemass}) we know that $\Lambda_h$ is finite.
\end{proof}

The above argument with the midpoint $\frac{1}{2}(g+g_0)$ was used in \cite{CC} in the homogeneous case, and in \cite[Corollary 3]{CZ}. Lemma \ref{lemma3} proves (ii) $\Rightarrow$ (i) in Theorem \ref{thm1}. Since any K\"ahler metric is balanced, it also proves (iii) $\Rightarrow$ (i).

It remains to prove that (i) implies (ii) and (iii). So {\em from now on until the end of \S\ref{sec6}, we will assume that $M^n$ is connected, $n\geq 2$, and $\Lambda_h<\infty$.} Note that at this stage we do not know whether $V$ is finite. This will be proved in Proposition \ref{prop3}.

We fix some notations for the rest of the article. A smooth positive volume form $\mu$ with $\int_M\mu =1$ will be written as $\mu =w\,\omega_h^n$, where $w$ is a smooth positive function, called the {\em density} of $\mu$. For $g\in {\mathcal H}$, besides the function $F=\log (\omega_g^n/\mu )$, we will often use the functions
\begin{equation*}
S=1+\tr_hg, \ \ \ \ \ \ r=\log S, \ \ \ \ \ \ \mbox{so that} \ \ \ \int_MS\,\omega_h^n\leq 1+\Lambda_h .
\end{equation*}
Note that $S\geq 1$ and $r\geq 0$. We will use $C$ to denote positive constants which depend only on $M^n$, $h$ and $g_0$, and $C_w$ to denote positive constants which may depend on $w$ and its derivatives as well. They may change from line to line.

\section{The variational problem for a fixed volume form}\label{sec3}

In this section we fix a smooth positive volume form $\mu =w\,\omega_h^n$ with $\int_M\mu =1$. We will show that $V$ is finite and that $\sup E_{\mu}=\log V$.

This was done in \cite[\S\S3--6]{CZ} when $h$ is balanced. In that case, with the normalization in \cite{CZ}, Stokes' theorem gives us
$$ \int_M(\tr_hg)\,\omega_h^n = 1 \ \ \ \ \ \mbox{for any} \ g\in {\mathcal H} . $$
For the arguments in \cite{CZ} that we need here, it suffices to have the upper bound
\begin{equation} \label{massbound}
\int_M(\tr_hg)\,\omega_h^n \leq \Lambda_h \ \ \ \ \ \mbox{for any} \ g\in {\mathcal H} .
\end{equation}
We will recall the results that we need from \cite{CZ} and indicate only the changes needed in their proofs.

\subsection{The dual measure}\label{dual-section}

First of all, $\sup E_{\mu}$ is finite. To see this, let $\tilde{h}=w^{1/n}h$, so that $\omega_{\tilde{h}}^n=\mu$. For any $g\in {\mathcal H}$, by the arithmetic-geometric mean inequality, Jensen's inequality and (\ref{massbound}), we have
\begin{equation} \label{Ebound}
E_{\mu}(g) = \int_M \log \frac{\omega_g^n}{\omega_{\tilde{h}}^n} \,\mu \, \leq \, n\log \Big( \frac{1}{n} \int_M (\tr_{\tilde{h}}g )\,\mu \Big) \, \leq \, n\log \Big( \frac{\Lambda_h}{n} \max_M w^{1-\frac{1}{n}} \Big) .
\end{equation}

Next, in order to measure the difference between two metrics $\hat{g}$ and $g$ at a given point, we introduce the quantity
\begin{equation} \label{defect}
D(\hat{g}, g) = \tr_{\hat{g}}g - \log \frac{\omega_g^n}{\omega_{\hat{g}}^n} - n = \sum_{i=1}^n (x_i -1-\log x_i ),
\end{equation}
where $x_1, \ldots , x_n$ are the eigenvalues of $g$ with respect to $\hat{g}$. Since $x-1-\log x\geq 0$ for any $x>0$, with equality only at $x=1$, we have $D(\hat{g},g)\geq 0$, and $D(\hat{g},g)=0$ if and only if $\hat{g}=g$ at the point.

Let ${\mathcal T}$ be the space of all continuous Hermitian tensors $k$ on $M^n$, equipped with the supremum norm. A {\em positive functional} ${\mathcal B}$ on ${\mathcal T}$ is a linear functional with ${\mathcal B}(k)\geq 0$ whenever $k\geq 0$. By the Riesz representation theorem, such a ${\mathcal B}$ is given by a positive measure with values in Hermitian matrices.

\begin{lemma}[{cf.\ \cite[Lemma 3]{CZ}}] \label{lemma4}
Let $\mu$ be a smooth positive volume form on $M^n$ with $\int_M\mu =1$. Then there exist a positive functional ${\mathcal B}$ on ${\mathcal T}$ and a measurable Hermitian metric $\hat{g}$, which is defined and positive definite almost everywhere, such that the following hold:
\begin{enumerate}
\item ${\mathcal B}\big( (da)^{1,1}\big) =0$ for any smooth real $1$-form $a$, and ${\mathcal B}(g_0)=n$. In particular, ${\mathcal B}(g)=n$ for any $g\in {\mathcal H}$.
\item For any $k\in {\mathcal T}$, it holds that
\begin{equation} \label{Lebesgue}
{\mathcal B}(k) = \int_M (\tr_{\hat{g}}k) \,\mu + {\mathcal B}_s(k),
\end{equation}
where ${\mathcal B}_s$ is a positive functional whose measure is concentrated on a set of $\mu$-measure zero.
\item For any $g\in {\mathcal H}$, it holds that
\begin{equation} \label{duality}
\sup E_{\mu}- E_{\mu}(g) = \int_M D(\hat{g},g)\, \mu + {\mathcal B}_s(g).
\end{equation}
\item Any maximizing sequence of $E_{\mu}$ converges to $\hat{g}$ in measure. Also, $\int_M (\tr_h\hat{g})\,\omega_h^n\leq \Lambda_h$.
\item For any $g\in {\mathcal H}$, the inequality $g\geq \frac{1}{2}\hat{g}$ holds outside of a set whose $\mu$-measure is at most $6\,(\sup E_{\mu}-E_{\mu}(g))$. In particular, $\tr_gg_0\leq 2\,\tr_{\hat{g}}g_0$ outside of this set.
\end{enumerate}
\end{lemma}

We will call ${\mathcal B}$ the {\em dual measure}, and ${\mathcal B}_s$ its {\em singular part}.

\begin{proof}
We only need to indicate two changes in the proof of \cite[Lemma 3]{CZ}.

As in \cite{CZ}, we use (\ref{functional}) to define $E_{\mu}(k)$ for any positive definite $k\in {\mathcal T}$, and let
$$ I(k) = \sup \{ E_{\mu}(k+(da)^{1,1}) \mid a \ \mbox{is a smooth real $1$-form with} \ k+(da)^{1,1}>0 \} . $$

In Step~1, to obtain a local upper bound for $I$, fix $k$ in its domain and take a constant $c>0$ such that $k'\leq c\,g_0$ for all $k'$ near $k$. By the monotonicity of $I$ and (\ref{Ebound}), we have
$$ I(k')\leq I(cg_0)=n\log c+\sup E_{\mu}<\infty. $$

As in Step~3 of \cite[Lemma~3]{CZ}, (\ref{duality}) implies that any maximizing sequence $\{g_j\}$ converges to $\hat{g}$ in measure. Passing to a subsequence, we may assume that $g_j$ converges to $\hat{g}$ almost everywhere. By Fatou's lemma and (\ref{massbound}), we get
\[ \int_M(\tr_h\hat{g})\,\omega_h^n \leq \liminf_{j\to\infty}\int_M(\tr_hg_j)\,\omega_h^n \leq \Lambda_h. \qedhere \]
\end{proof}

\subsection{The twisted pluriclosed flow}\label{flow-section}

Next we introduce the flow, which is the one in \cite[\S4]{CZ}. It contains a small parameter $\epsilon$. The case $\epsilon =0$ will be used in this section, while the case $\epsilon >0$ will be used in \S\ref{sec4}. For $g\in {\mathcal H}$, let $T$, $\eta$, $F$, $S$ and $r$ be as in \S\ref{sec2}. In addition to $\eta$, we will also need the contraction of the torsion of $g$ with the metric $h$. We write
$$ \eta_i = \sum_{k,\ell} g^{k\overline{\ell}}\, T_{ki\overline{\ell}}, \ \ \ \ \ \ \tilde{\eta}_i = \sum_{k,\ell} h^{k\overline{\ell}}\, T_{ki\overline{\ell}} . $$
Note that in the definition of $\tilde{\eta}$ the torsion $T$ is that of $g$, not of $h$. Introduce the functions
\begin{equation*}
\psi (r) = 1-\frac{1}{4(1+r)}, \ \ \ \ \ c(S)=\frac{\psi (\log S)}{S}, \ \ \ \ \ \Phi (S) = \int_1^S c(s)ds .
\end{equation*}
These are the functions in \cite[(19)]{CZ}, where the constant $\kappa$ is taken to be $\frac{1}{4}$. In \cite[\S9]{CZ} the constant $\kappa$ had to be sufficiently small, but the results in \cite[\S4]{CZ} hold for any $0<\kappa <\frac{1}{2}$. For $r\geq 0$ we have $\frac{3}{4}\leq \psi \leq 1$ and $\psi'(r)= \frac{1}{4(1+r)^2} \leq \psi (r)$. Therefore
\begin{equation*}
0<c(S)\leq \frac{1}{S}, \ \ \ \ \ 0\leq -\frac{c'(S)}{c(S)} = \frac{1}{S}\Big( 1- \frac{\psi'(r)}{\psi (r)} \Big) \leq \frac{1}{S}.
\end{equation*}
Let $0\leq \epsilon \leq 1$ be a constant. We consider the evolution equation
\begin{equation} \label{flow}
\frac{\partial}{\partial t} \omega_g \, = \, \sqrt{-1} \big( \partial \,\overline{\eta_{\epsilon}} - \dbar \eta_{\epsilon} \big) + \ddbar f_{\epsilon}, \ \ \ \ \ \eta_{\epsilon} = \eta + \epsilon c(S) \tilde{\eta}, \ \ \ f_{\epsilon } = F+ \epsilon \Phi (S),
\end{equation}
where $w$ does not depend on $t$. In local holomorphic coordinates, it is
\begin{equation} \label{flowcoord}
\frac{\partial}{\partial t} g_{i\overline{j}} = \partial_{\overline{j}} (\eta_{\epsilon})_i + \partial_i \overline{(\eta_{\epsilon})_j} + \partial_i \partial_{\overline{j}} f_{\epsilon}.
\end{equation}
The right hand side of (\ref{flow}) is equal to $(da)^{1,1}$ for the real $1$-form
$$ a=\sqrt{-1}\,(\overline{\eta_{\epsilon}}-\eta_{\epsilon}) +\frac{\sqrt{-1}}{2}(\dbar-\partial )f_{\epsilon} . $$
So any smooth positive solution with initial metric in ${\mathcal H}$ will stay in ${\mathcal H}$. When $\epsilon =0$, (\ref{flow}) is the pluriclosed flow of Streets and Tian \cite{ST} modified by the fixed term $\rho_\mu=-\ddbar \log \mu$. In fact, along the standard flow we have $[\omega_{g(t)}]_A=[\omega_{g(0)}]_A-t[\rho_\mu]_A$ (see \cite[\S5]{STreg}). Let us write ${\mathcal L}=\frac{\partial}{\partial t}-\Delta_g-\epsilon c(S)\Delta_h$ for the corresponding heat operator on functions.

\begin{proposition}[{\cite[Proposition 1]{CZ}}] \label{prop1}
For each fixed $w$, there are positive constants $a_w$ and $C_w$, which are independent of $\epsilon \in [0,1]$ and the initial metric, such that the following hold. Let $0<\delta \leq 1$, and let $g(0)\in {\mathcal H}$ satisfy $g(0)\geq \delta g_0$. Then (\ref{flow}) has a smooth positive solution $g(t)$ for $t\in [0,a_w\delta ]$, and on this interval we have
\begin{equation} \label{Qbound}
\tr_gg_0 \leq \frac{2n}{\delta } , \ \ \ \ \ \ {\mathcal L}(\tr_gg_0) \leq C_w (\tr_gg_0)^2.
\end{equation}
Moreover, when $\epsilon =0$, if $f$ is a solution to the heat equation $\frac{\partial}{\partial t}f=\Delta_gf$ on $[0,a_w\delta ]$ with $0<f(0)\leq A$ for some constant $A$, then $0<f\leq A$ and
\begin{equation} \label{Hamilton}
t\,|\partial \log f|_g^2 \leq C_w \log \frac{A}{f}.
\end{equation}
\end{proposition}

The point here is that the length $a_w\delta$ of the time interval does not depend on the upper bound or the derivatives of the initial metric $g(0)$. This is crucial for us, since the initial metrics will come from maximizing sequences, for which we have no such control.

The proof of \cite[Proposition 1]{CZ} does not use the balancedness of $h$. Indeed, all that is needed of $h$ is that $h$, $h^{-1}$ and their derivatives are bounded in a fixed finite collection of coordinate balls, and that $\tr_gh\leq C\,\tr_gg_0$. These hold for any Hermitian metric $h$.

\subsection{Absolute continuity of the dual measure}\label{volume-section}

In this subsection and the next one we consider the flow (\ref{flow}) with $\epsilon =0$. Let us write
\begin{equation*}
{\mathcal D}(g,w) = \int_M \Big( \frac{1}{2}|T|^2_g+|\eta +\partial F|^2_g\Big) \mu .
\end{equation*}
When $\epsilon =0$, the flow depends only on $g$ and the fixed volume form $\mu$.

\begin{lemma}[{\cite[Lemma 8]{CZ}}] \label{lemma5}
Along the flow (\ref{flow}) with $\epsilon =0$ we have
\begin{equation} \label{entropy}
\frac{d}{dt} E_{\mu}(g) = {\mathcal D}(g,w) .
\end{equation}
Also, there is a constant $C$ depending only on $n$ such that for any $g\in {\mathcal H}$ it holds that
\begin{equation} \label{DT}
\int_M \big( |T|^2_g + |\eta|^2_g + |\partial F|^2_g\big) \mu \leq C\,{\mathcal D}(g,w).
\end{equation}
\end{lemma}

We will also need a bound on the integral of $\tr_gg_0$. Let $g=g(t)$ be the solution in Proposition~\ref{prop1}, where $0\leq \epsilon \leq 1$. By (\ref{Lebesgue}),
$$ \int_M (\tr_{\hat{g}}g_0)\,\mu \leq {\mathcal B}(g_0)=n. $$
So by applying Lemma~\ref{lemma4}(v) outside the exceptional set and (\ref{Qbound}) on it, we get
\begin{equation} \label{integralQ}
\int_M (\tr_gg_0)\,\mu \, \leq \, 2n+\frac{12n}{\delta} \big( \sup E_{\mu}-E_{\mu}(g)\big) .
\end{equation}

By Lemmas~\ref{lemma4} and \ref{lemma5}, Proposition~\ref{prop1} and (\ref{parts2}), we can now apply the cut-off argument of \cite{CZ}.

\begin{proposition}[{\cite[Proposition 2]{CZ}}] \label{prop2}
The singular part ${\mathcal B}_s$ of the dual measure in Lemma \ref{lemma4} is zero. In particular,
\begin{equation} \label{nosingular}
\int_M (\tr_{\hat{g}}g_0)\,\mu = n .
\end{equation}
\end{proposition}

\subsection{The volume of the Aeppli class}\label{sup-section}

By (\ref{nosingular}), the two terms of order $\delta$ in the proof of \cite[Lemma 9]{CZ} cancel.

\begin{lemma}[{\cite[Lemma 9]{CZ}}] \label{lemma6}
For each sufficiently small $\delta >0$, there exists $g(0)\in {\mathcal H}$ such that $g(0)\geq \delta g_0$, and $\sup E_{\mu}-E_{\mu}(g(0))=o(\delta )$ as $\delta \rightarrow 0$.
\end{lemma}

\begin{lemma}[{cf.\ \cite[Proposition 3]{CZ}}] \label{lemma7}
There exists a family of metrics $g_{\delta}\in {\mathcal H}$ with $E_{\mu}(g_{\delta})\rightarrow \sup E_{\mu}$ as $\delta \rightarrow 0$, such that
\begin{equation} \label{L1limit}
\log \frac{\omega_{g_{\delta}}^n}{\mu} \longrightarrow \sup E_{\mu} \ \ \ \mbox{in} \ L^1(\mu ) .
\end{equation}
Consequently,
$$ \log (\omega_{\hat{g}}^n/\mu )= \sup E_{\mu} \ \ \ \mbox{almost everywhere}. $$
\end{lemma}

\begin{proof}
Let $g(t)$ be the solution to (\ref{flow}) with $\epsilon=0$ and initial metric given by Lemma~\ref{lemma6}. By averaging (\ref{entropy}) over $[0,a_w\delta]$, we can choose $g_{\delta}=g(t_{\delta})$ such that
$$ E_{\mu}(g_{\delta})\longrightarrow \sup E_{\mu}, \qquad {\mathcal D}(g_{\delta},w)\longrightarrow 0. $$

Write $F=\log (\omega_{g_{\delta}}^n/\mu )$. By the Cauchy-Schwarz inequality, (\ref{massbound}) and (\ref{DT}), we have
$$ \int_M|\partial F|_h\,\mu \leq \Big( \int_M(\tr_hg_{\delta})\,\mu \Big)^{\frac{1}{2}}\Big( \int_M|\partial F|^2_{g_{\delta}}\,\mu \Big)^{\frac{1}{2}} \leq \Big( \Lambda_h\max_Mw \cdot C\,{\mathcal D}(g_{\delta},w)\Big)^{\frac{1}{2}} \longrightarrow 0 . $$
Since $\int_MF\mu=E_{\mu}(g_{\delta})$, (\ref{L1limit}) follows from the Poincar\'e inequality. The last assertion follows from Lemma~\ref{lemma4}(iv).
\end{proof}

Let $\nu$ be another smooth positive volume form on $M^n$ with $\int_M\nu=1$. Since $\nu/\mu$ is bounded, the convergence in (\ref{L1limit}) also holds in $L^1(\nu)$. Thus, as in \cite[\S6]{CZ},
$$ \sup E_{\mu}-\sup E_{\nu} \leq \int_M \Big( \log \frac{\nu}{\mu}\Big) \,\nu \leq \int_M \Big( \frac{\nu}{\mu}-1\Big)^2 \mu , $$
where the last inequality follows from $\log x\leq x-1$ and $\int_M\nu=\int_M\mu$. Divide the line segment joining $\mu$ and $\nu$ into $N$ equal parts. The densities along this segment have a common positive lower bound. So by applying the above estimate in both directions, we see that the suprema at consecutive points differ by at most $C_{\mu,\nu}/N^2$. Thus $|\sup E_{\mu}-\sup E_{\nu}|\leq C_{\mu,\nu}/N$, and hence $\sup E_{\mu}$ is independent of $\mu$.

Now for any $g\in{\mathcal H}$, take $\nu=\omega_g^n/\int_M\omega_g^n$. By Jensen's inequality, $E_{\mu}(g)\leq \log\int_M\omega_g^n=E_{\nu}(g)\leq \sup E_{\mu}$. In view of (\ref{Ebound}), we obtain the following.

\begin{proposition}[{cf.\ \cite[Theorem 2(i)]{CZ}}] \label{prop3}
The supremum $V$ is finite, and $\sup E_{\mu}=\log V$ for any smooth positive volume form $\mu$ on $M^n$ with $\int_M\mu=1$. In particular, (i) implies (ii) in Theorem~\ref{thm1}.
\end{proposition}

We will need two consequences of this proposition. The first one is a bound which will be used in \S\ref{sec6}. For $g\in {\mathcal H}$, let $e_2(g)=\sum_{i<k}\lambda_i\lambda_k$, where $\lambda_1, \ldots ,\lambda_n$ are the eigenvalues of $g$ with respect to $h$. Since $V<\infty$ and $\omega_h\leq C\omega_0$, by (\ref{mixed}) with $k=2$ we have
\begin{equation} \label{e2}
\int_M e_2(g)\,\omega_h^n = \binom{n}{2} \int_M \omega_g^2\wedge \omega_h^{n-2} \leq C \ \ \ \ \ \mbox{for any} \ g\in {\mathcal H}.
\end{equation}

The second one concerns the dependence of $\hat{g}$ on $\mu$. For $\mu=w\,\omega_h^n$, we will denote by $\hat{g}_w$ the metric in Lemma~\ref{lemma4}, which is unique up to a set of measure zero by part (iv) of that lemma.

\begin{lemma}[{\cite[Lemma 10]{CZ}}] \label{lemma8}
Let $w$ and $w'$ be smooth positive functions on $M^n$ with $\int_Mw\,\omega_h^n=\int_Mw'\omega_h^n=1$. Then
\begin{equation*}
\int_M D(\hat{g}_w, \hat{g}_{w'})\, w\,\omega_h^n \leq \int_M w\log \frac{w}{w'}\,\omega_h^n ,
\end{equation*}
where $D$ is defined by (\ref{defect}). In particular, if $w'$ converges to $w$ smoothly, then $\hat{g}_{w'}$ converges to $\hat{g}_w$ in measure.
\end{lemma}

\section{Estimates for the logarithm of the trace}\label{sec4}

Now we turn to the proof of (i) $\Rightarrow$ (iii). In the proof of Lemma \ref{lemma7} we have seen that there are nearly maximizing metrics $g$ for which the integral of $|T|^2_g$ is small. This is not enough for us to produce a closed limit, since the norm is taken with respect to $g$ itself, and $g$ could be very large compared with the fixed metric $h$. The purpose of this section is to establish an estimate on the derivative of $r=\log (1+\tr_hg)$. It will control the error when we cut off the set where $\tr_hg$ is large. Here the balancedness of $h$ was used in \cite{CZ} in a more essential way, and the argument has to be modified. We will give the details, except for the part which is the same as in \cite{CZ}.

{\em From now on, all integrals without specified measure are over $M^n$ with respect to $\omega_h^n$, namely, $\int f=\int_M f\omega_h^n$.} Recall that $C$ stands for constants which depend only on $M^n$, $h$ and $g_0$. In this section it is important that such constants are independent of the density $w$. The constants which may depend on $w$ will always be denoted by $C_w$.

\subsection{Integration by parts with respect to $h$}

For a smooth $(1,0)$-form $\beta$ we define its divergence by $\mathrm{div}_h\beta = \re\sum_{i,j} h^{i\overline{j}}\partial_{\overline{j}}\beta_i$, so that $\Delta_hf=\mathrm{div}_h(\partial f)$ for any real function $f$. Applying (\ref{parts1}) to the metric $h$, the volume form $\omega_h^n$ (so $F=0$), and the $(1,0)$-form $f\beta$, we get
\begin{equation} \label{partsh}
\int f\,\mathrm{div}_h\beta = \int (f\eta^h-\partial f,\,\beta )_h .
\end{equation}
When $h$ is balanced, we have $\eta^h=0$, and (\ref{partsh}) implies that $\Delta_h$ is self-adjoint. This was used in \cite{CZ}. For a general Hermitian metric $h$, let us consider the operator
\begin{equation} \label{Lh}
L_hf = \Delta_hf-(\eta^h,\partial f)_h .
\end{equation}
Letting $f=f_1$ and $\beta =\partial f_2$ in (\ref{partsh}), we get
\begin{equation} \label{Lself}
\int f_1\,L_hf_2 = -\int (\partial f_1,\partial f_2)_h
\end{equation}
for any smooth real functions $f_1$, $f_2$. So $L_h$ is self-adjoint with respect to $\omega_h^n$. The operator which appears in the pointwise inequality (\ref{CL}) below is $\Delta_h$, while the one we will use in \S\ref{sec5} to choose the densities is $L_h$. Thus we have to control the contribution of the first order term in (\ref{Lh}) after integration, uniformly in $w$.

\subsection{The inequality for $\log S$}

Let $g\in {\mathcal H}$. Fix a point and let $\lambda_1, \ldots ,\lambda_n$ be the eigenvalues of $g$ with respect to $h$ at the point. Denote by $\nabla^h$ the Chern connection of $h$. As in \cite[\S7.2]{CZ}, we choose a local {\em holomorphic} frame $\{ e_1, \ldots ,e_n\}$ of the holomorphic tangent bundle near the point, such that at the point we have $\nabla^he_i=0$ and
$$ g(e_i,\overline{e}_j)=\delta_{ij}, \ \ \ \ \ \ h(e_i,\overline{e}_j)=\frac{1}{\lambda_i}\,\delta_{ij} . $$
Such a frame always exists, as one can always find a holomorphic frame which is normal at the point for $\nabla^h$, then modify it by a constant change. Note that we do not require the frame to come from coordinates. Write
$$ Y_{ki\overline{p}} = (\nabla^h_{e_k}g)(e_i,\overline{e}_p), \ \ \ \ \ r_k=\partial r(e_k) $$
and consider the quantity
\begin{equation*}
{\mathcal U} = \frac{1}{S}\sum_{k,i,p} \lambda_i|Y_{ki\overline{p}}|^2 - |\partial r|^2_g .
\end{equation*}
Since $Sr_k=\partial S(e_k)=\sum_i\lambda_iY_{ki\overline{i}}$ and $\sum_i\lambda_i=S-1$, by expanding the squares we get
\begin{equation} \label{U}
{\mathcal U} = \frac{1}{S} \sum_{k,i,p}\lambda_i|Y_{ki\overline{p}}-r_k\delta_{ip}|^2 + \frac{1}{S}|\partial r|^2_g \geq 0.
\end{equation}
Clearly ${\mathcal U}$ is a globally defined function on $M^n$.

\begin{lemma} \label{lemma9}
Let $w$ be a smooth positive function on $M^n$ with $\int w=1$. Then for any $g\in {\mathcal H}$ it holds that
\begin{eqnarray}
&& \Delta_gr \, \geq \, {\mathcal U} - C\,\tr_gg_0 - \frac{1}{2}|T|^2_g + \frac{1}{S}\big( \Delta_h\log w + \mathrm{div}_h(2\eta +\partial F)\big) , \label{CL} \\
&& \frac{1}{S}\, \big|\partial r-\partial \log w-(\eta +\partial F)+\eta^h\big|^2_h \, \leq \, n\,{\mathcal U} . \label{crucial}
\end{eqnarray}
\end{lemma}

\begin{proof}
The inequality (\ref{CL}) is the same as \cite[(58)]{CZ}, whose proof does not need $h$ to be balanced. Let us describe where the terms come from, and refer to \cite[\S7.1 and \S7.2]{CZ} for the details. Denote by $Ric^{(2)}$ the second Ricci curvature of $g$, namely, $Ric^{(2)}_{i\overline{j}}=\sum_sR_{s\overline{s}i\overline{j}}$ under any $g$-unitary frame. Under the above frame, a direct computation gives
$$ \Delta_gS = -\tr_hRic^{(2)} + \sum_{k,i}\lambda_i^2R^h_{k\overline{k}i\overline{i}} + \sum_{k,i,p}\lambda_i|Y_{ki\overline{p}}|^2 , $$
where $R^h$ is the curvature of $\nabla^h$. Since $R^h$ is bounded and $|e_i|^2_h=\frac{1}{\lambda_i}$, the second term on the right hand side is at least $-CS\,\tr_gh$. For the first term, since $g$ is pluriclosed, we can use (\ref{SKT}) and the first Bianchi identity to express $Ric^{(2)}$ in terms of the first Ricci curvature $-\sqrt{-1}\partial \dbar \log \det (g)$, the derivative of $\eta$, and a quadratic term in $T$. The result is
$$ -\tr_hRic^{(2)} \geq \Delta_h\log w + \mathrm{div}_h(2\eta +\partial F) - \frac{1}{2}(S-1)|T|^2_g - C , $$
which is \cite[(56)]{CZ}. Now (\ref{CL}) follows from these two formulas, since $\Delta_gr=\frac{1}{S}\Delta_gS-|\partial r|^2_g$, while $\frac{1}{S}\leq \tr_gh\leq C\,\tr_gg_0$.

The proof of (\ref{crucial}) is where the torsion of $h$ enters. We claim that
\begin{equation} \label{contraction}
\sum_p Y_{pi\overline{p}} = \eta_i+\partial_iF+\partial_i\log w-\eta^h_i .
\end{equation}
The left hand side is the trace of $\nabla^hg$ with respect to $g$, so it can be computed in local holomorphic coordinates. Let $\Gamma^h$ be the connection coefficients of $\nabla^h$, so that $\nabla^h_{\partial_k}\partial_i=\sum_p(\Gamma^h)^p_{ki}\partial_p$. By the definition of the torsion $1$-form of $h$, we have
$$ \sum_p(\Gamma^h)^p_{pi} = \sum_p (\Gamma^h)^p_{ip} + \eta^h_i = \partial_i\log \det (h)+\eta^h_i . $$
Therefore the left hand side of (\ref{contraction}) is equal to
\begin{eqnarray*}
\sum_{p,q}g^{p\overline{q}}\partial_pg_{i\overline{q}} - \sum_p(\Gamma^h)^p_{pi} & = & \eta_i + \partial_i\log \det (g)-\partial_i\log \det (h) -\eta^h_i \\
& = & \eta_i+\partial_iF+\partial_i\log w-\eta^h_i .
\end{eqnarray*}
So the claim holds. Now write $\beta =\partial r-\partial \log w-(\eta +\partial F)+\eta^h$. By (\ref{contraction}) and the Cauchy-Schwarz inequality, we have
$$ |\beta |^2_h = \sum_i\lambda_i|\beta_i|^2 = \sum_i \lambda_i\Big| \sum_p (Y_{pi\overline{p}}-r_p\delta_{ip})\Big|^2 \leq n\sum_{i,p}\lambda_i|Y_{pi\overline{p}}-r_p\delta_{ip}|^2 . $$
Dividing both sides by $S$ and using (\ref{U}), we get (\ref{crucial}).
\end{proof}

Compared with the case when $h$ is balanced, the inequality (\ref{CL}) is unchanged, while there is an extra term $\eta^h$ in (\ref{crucial}).

\subsection{The function $v$ and the moment}

Recall that $\psi (r)=1-\frac{1}{4(1+r)}$. For $g\in {\mathcal H}$ and $w$ as above, let us introduce the function
\begin{equation} \label{v}
v=\frac{4}{3}\,\frac{w\,\psi (r)}{S} .
\end{equation}
It is a small modification of the quotient $w/S$ which was used in \cite{CZ}. The reason for this choice is that, when we multiply (\ref{CL}) by $w\psi (r)$, the coefficient in front of $\Delta_h\log w$ is exactly $\frac{3}{4}v$. Since $\psi \geq \frac{3}{4}$, while $\psi (r)e^{-r}$ is decreasing in $r$ and equals $\frac{3}{4}$ at $r=0$, we have
\begin{equation} \label{vbound}
\frac{w}{S}\leq v\leq w, \ \ \ \ \ \ \ \int v\leq 1 .
\end{equation}
Also, for any $(1,0)$-form $\beta$ we have $|\beta|^2_h\leq (\tr_hg)|\beta|^2_g\leq S|\beta|^2_g$, hence
\begin{equation} \label{vnorm}
v|\beta|^2_h\leq \frac{4}{3}\,w\psi (r)|\beta|^2_g .
\end{equation}
Given any smooth real function $\xi$ on $M^n$, we define the {\em moment} of $v$ against $\xi$ by
\begin{equation} \label{moment}
{\mathcal M}(g,w;\xi ) = -\int v\,L_h\xi = \int (\partial v,\partial \xi )_h ,
\end{equation}
where the second equality is due to (\ref{Lself}). The first expression does not involve any derivative of $g$. So it also makes sense for the metric $\hat{g}_w$ in \S\ref{sup-section}, which is only measurable. Namely, we define
\begin{equation} \label{momentw}
\hat{v}_w=\frac{4}{3}\,\frac{w\,\psi (\log \hat{S}_w)}{\hat{S}_w}, \ \ \ \ \hat{S}_w=1+\tr_h\hat{g}_w, \ \ \ \ \ \ {\mathcal M}_w(\xi ) = -\int \hat{v}_w\,L_h\xi .
\end{equation}

\begin{lemma} \label{lemma10}
Let $w$ be a smooth positive function on $M^n$ with $\int w=1$. Then the following hold:
\begin{enumerate}
\item $0<\hat{v}_w\leq w$ almost everywhere, and $\displaystyle \int \frac{w}{\hat{v}_w}\leq 1+\Lambda_h$.
\item $|{\mathcal M}(g,w;\xi )|\leq \max_M|L_h\xi |$ for any $g\in {\mathcal H}$. If a sequence in ${\mathcal H}$ converges to $\hat{g}_w$ in measure, then the corresponding functions $v$ converge to $\hat{v}_w$ in $L^2$, and the corresponding moments converge to ${\mathcal M}_w(\xi )$.
\item If $w'$ converges to $w$ smoothly, then $\hat{v}_{w'}$ converges to $\hat{v}_w$ in $L^2$.
\end{enumerate}
\end{lemma}

\begin{proof}
As in (\ref{vbound}) we have $\hat{v}_w\leq w$ and $w/\hat{v}_w\leq \hat{S}_w$, so part (i) follows from part (iv) of Lemma \ref{lemma4}. The first statement in part (ii) is clear since $\int v\leq 1$. The other statements hold because the functions $v$ and $\hat{v}_{w'}$ are bounded by $w$ and $w'$, respectively, while $\hat{g}_{w'}$ converges to $\hat{g}_w$ in measure by Lemma \ref{lemma8}. So we can apply the bounded convergence theorem, which also holds for convergence in measure.
\end{proof}

\subsection{The first order derivatives}

For $g\in {\mathcal H}$, besides ${\mathcal D}(g,w)$ we consider the following two nonnegative integrals:
\begin{equation*}
I_1(g,w)=\int w\,{\mathcal U}, \ \ \ \ \ \ \ I_2(g,w)=\int w\,\psi'(r)\,|\partial r|^2_g .
\end{equation*}
The first one controls the covariant derivative $\nabla^hg$ after normalization by the trace. The second one will be used in \S\ref{sec6} to control the cost of cutting off the set where $S$ is large. Here the weight $\psi'(r)=\frac{1}{4(1+r)^2}$ goes to zero as $r\rightarrow \infty$, but its square root is not integrable on $[0,\infty )$. So the function $\log (1+r)$, whose derivative is $2\sqrt{\psi'}$, is unbounded, and it can be used to define the cut-off function.

\begin{lemma} \label{lemma11}
For any $g\in {\mathcal H}$ and any smooth positive function $w$ with $\int w=1$, write ${\mathcal D}$, $I_1$, $I_2$ for ${\mathcal D}(g,w)$, $I_1(g,w)$, $I_2(g,w)$. Then we have
\begin{eqnarray}
&& \int |\partial \sqrt{v}\,|^2_h \, \leq \, C(1+{\mathcal D}+I_1+I_2) , \label{grad1}\\
&& \int v\,|2\eta +\partial F|^2_h \, \leq \, C\,{\mathcal D} , \label{grad2} \\
&& \int v\,|\partial \log w|_h \, \leq \, C\big( 1+\sqrt{{\mathcal D}}+\sqrt{I_1}+\sqrt{I_2}\,\big) , \label{grad3}
\end{eqnarray}
where the constants $C$ are independent of $g$ and $w$.
\end{lemma}

\begin{proof}
The inequality (\ref{grad2}) follows from (\ref{vnorm}) and (\ref{DT}). Next, we have
\begin{equation} \label{wr}
\int v\,|\partial \log w-\partial r|^2_h \leq C(1+{\mathcal D}+I_1) .
\end{equation}
This is because by (\ref{crucial}) the form $\partial \log w-\partial r$ is the sum of three terms: $-(\eta +\partial F)$, $\eta^h$, and a $(1,0)$-form whose squared norm under $h$ is at most $nS\,{\mathcal U}$. By (\ref{vnorm}), the first one contributes at most $C{\mathcal D}$. The second one is a bounded form and $\int v\leq 1$. For the third one we use $vS\leq \frac{4}{3}w$.

Taking the logarithm of (\ref{v}) we get
$$ \partial \log v = (\partial \log w-\partial r)+\frac{\psi'(r)}{\psi (r)}\,\partial r . $$
By (\ref{vnorm}) and $\frac{3}{4}\leq \psi$, $\psi'\leq \frac{1}{4}$, the last term satisfies $\int v\,\big( \frac{\psi'}{\psi}\big)^2|\partial r|^2_h\leq C\,I_2$. Since $4|\partial \sqrt{v}\,|^2_h = v|\partial \log v|^2_h$, (\ref{grad1}) follows from (\ref{wr}).

Finally, since $v\leq \frac{4}{3}wS^{-1}$ and $|\partial r|_h\leq \sqrt{S}\,|\partial r|_g$, by the Cauchy-Schwarz inequality we have
$$ \int v\,|\partial r|_h \leq \frac{4}{3}\int \frac{w}{\sqrt{S}}\,|\partial r|_g \leq \frac{4}{3}\,\sqrt{I_2}\, \Big( \int \frac{w}{S\psi'(r)}\Big)^{\frac{1}{2}} \leq C\sqrt{I_2} . $$
Here we used the fact that the function $\frac{1}{S\psi'(r)}=4e^{-r}(1+r)^2$ is bounded for $r\geq 0$. Since $\int v\leq 1$, by (\ref{wr}) the integral of $v|\partial \log w-\partial r|_h$ is at most $C(1+\sqrt{{\mathcal D}}+\sqrt{I_1}\,)$. Adding these two up, we get (\ref{grad3}).
\end{proof}

We emphasize that no a priori bound on the derivatives of $w$ is needed in the above lemma. In particular, (\ref{grad3}) allows us to control the extra term $\int v\,(\eta^h,\partial\log w)_h$ in (\ref{term1}) below.

\subsection{Variation along the perturbed flow}

Now we consider the flow (\ref{flow}) with $\epsilon >0$, and compare the variation of $E_{\mu}$ along it with the integral of (\ref{CL}), where $\mu =w\,\omega_h^n$ as before.

\begin{proposition} \label{prop4}
There exists a constant $\epsilon_0\in (0,1]$ depending only on $M^n$, $h$ and $g_0$, such that along the flow (\ref{flow}) with $0<\epsilon \leq \epsilon_0$ it holds that
\begin{equation} \label{mixedentropy}
\frac{d}{dt}E_{\mu}(g) \geq \frac{1}{2}{\mathcal D}+\epsilon \,\Big\{ \frac{3}{8}I_1+\frac{1}{2}I_2-\frac{3}{4}{\mathcal M}(g,w;\log w) - C\Big( 1+\int w\,\tr_gg_0\Big) \Big\} ,
\end{equation}
where ${\mathcal D}$, $I_1$, $I_2$ are the integrals for $g=g(t)$, and $C$ is independent of $w$.
\end{proposition}

\begin{proof}
By (\ref{flowcoord}), (\ref{parts1}) and (\ref{parts2}), the perturbation term in the flow contributes
$$ \epsilon \int w\,\big( 2c\tilde{\eta}+\partial \Phi (S), \,\eta +\partial F\big)_g $$
to the derivative of $E_{\mu}$. Since $\partial \Phi (S)=c\,\partial S=\psi \,\partial r$, by the computation in Lemma \ref{lemma5} we get
\begin{equation} \label{pert}
\frac{d}{dt}E_{\mu}(g) = {\mathcal D}+2\epsilon \int w\,(\eta +\partial F ,c\tilde{\eta})_g+\epsilon \int w\psi \,(\eta +\partial F ,\partial r)_g .
\end{equation}
Under a $g$-unitary frame which diagonalizes $h$, we have $\tilde{\eta}_i=\sum_p\lambda_pT^p_{pi}$. Since $c^2\sum_p\lambda_p^2\leq 1$, we get $|c\tilde{\eta}|_g\leq |T|_g$. So the second term on the right hand side of (\ref{pert}) is bounded by $C\epsilon {\mathcal D}$ in absolute value.

Let us look at the last term in (\ref{pert}). By (\ref{parts1}) with $\beta =\psi (r)\partial r$, and then by (\ref{CL}), we have
\begin{eqnarray}
\int w\psi \,(\eta +\partial F ,\partial r)_g & = & I_2+\int w\psi \,\Delta_gr \nonumber \\
& \geq & I_2+\int w\psi \Big( {\mathcal U}-C\,\tr_gg_0-\frac{1}{2}|T|^2_g\Big) \nonumber \\
&& + \, \frac{3}{4}\int v\,\big( \Delta_h\log w+\mathrm{div}_h(2\eta +\partial F)\big) . \label{lower}
\end{eqnarray}
Since $\frac{3}{4}\leq \psi \leq 1$, the second term on the right hand side of (\ref{lower}) is at least $\frac{3}{4}I_1-C\int w\,\tr_gg_0-{\mathcal D}$. For the last term, by (\ref{Lh}) and (\ref{moment}) we have
\begin{equation} \label{term1}
\int v\,\Delta_h\log w = -{\mathcal M}(g,w;\log w)+\int v\,(\eta^h,\partial \log w)_h ,
\end{equation}
while by (\ref{partsh}) and $\partial v=2\sqrt{v}\,\partial \sqrt{v}$ we have
\begin{equation} \label{term2}
\int v\,\mathrm{div}_h(2\eta +\partial F) = \int \big( v\eta^h-2\sqrt{v}\,\partial \sqrt{v},\, 2\eta +\partial F\big)_h .
\end{equation}
Since $\eta^h$ is bounded, by Lemma \ref{lemma11} and the Cauchy-Schwarz inequality, the last term in (\ref{term1}) and the right hand side of (\ref{term2}) are bounded in absolute value by
$$ C\big( 1+\sqrt{{\mathcal D}}+\sqrt{I_1}+\sqrt{I_2}\,\big) + C\big( 1+\sqrt{{\mathcal D}}+\sqrt{I_1}+\sqrt{I_2}\,\big) \sqrt{{\mathcal D}} \, \leq \, \frac{1}{2}I_1+\frac{1}{2}I_2+C(1+{\mathcal D}) . $$
Substituting these estimates into (\ref{lower}), we get
$$ \int w\psi \,(\eta +\partial F ,\partial r)_g \geq \frac{3}{8}I_1+\frac{1}{2}I_2-\frac{3}{4}{\mathcal M}(g,w;\log w)-C\Big( 1+\int w\,\tr_gg_0\Big) -C\,{\mathcal D} . $$
By (\ref{pert}), all the terms with $\epsilon {\mathcal D}$ add up to at least $-C\epsilon {\mathcal D}$. So when $\epsilon_0$ is sufficiently small they are absorbed by $\frac{1}{2}{\mathcal D}$, and (\ref{mixedentropy}) is proved.
\end{proof}

Now we see the role of the perturbation in (\ref{flow}). We have no direct control on the left hand side of (\ref{lower}), but it is exactly the integral appearing in the last term of the variation formula (\ref{pert}). We should point out that this variation could be large even when $E_{\mu}(g)$ is close to $\sup E_{\mu}$. However, the integral of the variation in time is at most $\sup E_{\mu}-E_{\mu}(g(0))$, so its average in time can be bounded from above by choosing the initial metric as in Lemma \ref{lemma6}. This will be enough for us. Note also that besides the nonnegative term $\frac{1}{2}{\mathcal D}$, the only term on the right hand side of (\ref{mixedentropy}) which involves the derivatives of $w$ is the moment against $\log w$.

\subsection{The limit for a fixed density}

In this subsection we fix $w$ and let $\epsilon \rightarrow 0$ in (\ref{mixedentropy}).

\begin{proposition} \label{prop5}
There is a constant $C$ depending only on $M^n$, $h$ and $g_0$, such that for any smooth positive function $w$ with $\int w=1$, there exists a sequence $g_j\in {\mathcal H}$ which converges to $\hat{g}_w$ in measure and satisfies the following:
\begin{eqnarray}
&& {\mathcal D}(g_j,w)\rightarrow 0, \ \ \ \ \ \ \limsup_{j\rightarrow \infty} \Big( \frac{3}{8}I_1(g_j,w)+\frac{1}{2}I_2(g_j,w)\Big) \leq \frac{3}{4}{\mathcal M}_w(\log w)+C , \label{fixed} \\
&& \limsup_{j\rightarrow \infty} \int w\,\tr_{g_j}g_0\leq n . \label{inverse}
\end{eqnarray}
In particular, ${\mathcal M}_w(\log w)\geq -\frac{4}{3}C$. If we have ${\mathcal M}_w(\log w)\leq 0$ in addition, then $\sqrt{\hat{v}_w}\in W^{1,2}$, and
\begin{equation} \label{root}
\int |\partial \sqrt{\hat{v}_w}\,|^2_h\leq C' ,
\end{equation}
where $C'$ is a constant which is also independent of $w$.
\end{proposition}

\begin{proof}
The choice of the metrics is the same as in \cite[Proposition 5]{CZ}, with (\ref{mixedentropy}) in place of the variation inequality there. For the lower bound in \S\ref{sec6} we will need the precise constant $n$ in (\ref{inverse}), which we obtain in Step~3. Write $\mu =w\,\omega_h^n$. Let $0<\epsilon \leq \epsilon_0$. By Lemma \ref{lemma6}, we can choose $\delta =\delta (\epsilon )\in (0,1)$, which goes to zero as $\epsilon \rightarrow 0$, and an initial metric $g(0)\in {\mathcal H}$, such that
$$ g(0)\geq \delta g_0, \ \ \ \ \ \ \sup E_{\mu}-E_{\mu}(g(0)) \leq \epsilon^2\delta . $$
Let $g(t)$ be the solution to (\ref{flow}) on $[0,a_w\delta ]$, and write $\rho (t)=\sup E_{\mu}-E_{\mu}(g(t))\geq 0$. All the estimates below are for $0\leq t\leq a_w\delta$, and we use $o(1)$ to denote quantities which go to zero as $\epsilon \rightarrow 0$ for our fixed $w$, uniformly in $t$.

\vsv

{\em Step 1: $\rho (t)$ remains small compared with $\delta$.} By (\ref{integralQ}) we have $\int w\,\tr_gg_0\leq 2n+\frac{12n}{\delta}\rho (t)$, while the moments ${\mathcal M}(g(t),w;\log w)$ are bounded by $\max_M|L_h\log w|$. So by dropping the nonnegative terms in (\ref{mixedentropy}) we get
$$ \rho'(t)\leq C_w\epsilon \Big( 1+\frac{\rho (t)}{\delta}\Big) . $$
Since $\rho (0)\leq \epsilon^2\delta$ and $t\leq a_w\delta$, by integrating this inequality we get $1+\frac{\rho (t)}{\delta}\leq (1+\epsilon^2)e^{C_wa_w\epsilon}$. Hence $\frac{\rho (t)}{\delta}=o(1)$. As a consequence,
\begin{equation} \label{Qo1}
\int w\,\tr_gg_0\leq 2n+o(1), \ \ \ \ \ \ {\mathcal M}(g(t),w;\log w)={\mathcal M}_w(\log w)+o(1) .
\end{equation}
Here the second part holds because for any sequence of $\epsilon \rightarrow 0$ and any choice of $t$ for each $\epsilon$, the resulting metrics form a maximizing sequence of $E_{\mu}$, so we can apply part (iv) of Lemma \ref{lemma4} and part (ii) of Lemma \ref{lemma10}.

\vsv

{\em Step 2: the choice of the time.} Integrate (\ref{mixedentropy}) over $[0,a_w\delta ]$, and divide it by $\epsilon a_w\delta$. The change of $E_{\mu}$ is at most $\rho (0)\leq \epsilon^2\delta$. So by (\ref{Qo1}) we get
$$ \frac{1}{a_w\delta}\int_0^{a_w\delta} \Big( \frac{1}{2\epsilon}{\mathcal D}+\frac{3}{8}I_1+\frac{1}{2}I_2\Big) dt \leq \frac{3}{4}{\mathcal M}_w(\log w)+C+\frac{\epsilon}{a_w}+o(1) . $$
For each $\epsilon$, let $g_{\epsilon}$ be the metric $g(t)$ at a time when the integrand is no more than its average. Since $w$ is fixed, $\frac{\epsilon}{a_w}$ goes to zero as $\epsilon \rightarrow 0$. As all the terms on the left hand side are nonnegative, we get (\ref{fixed}) for $g_{\epsilon}$. Also, since the upper limit in (\ref{fixed}) is nonnegative, we have ${\mathcal M}_w(\log w)\geq -\frac{4}{3}C$. We remark that the constant $a_w$ may go to zero when $w$ varies. This causes no problem, since here $\epsilon$ goes to zero for each fixed $w$.

\vsv

{\em Step 3: the sharp bound (\ref{inverse}).} In (\ref{Qo1}) the limiting upper bound is $2n$, where the factor $2$ comes from $g\geq \frac{1}{2}\hat{g}$ in Lemma \ref{lemma4}. To improve it, let $0<s<1$. At any point where $g\geq (1-s)\hat{g}_w$ fails, at least one of the eigenvalues of $g$ with respect to $\hat{g}_w$ is less than $1-s$, so $D(\hat{g}_w,g)\geq -s-\log (1-s)\geq \frac{1}{2}s^2$. By (\ref{duality}), the $\mu$-measure of the set of such points is at most $\frac{2}{s^2}\rho (t)$. On this set we use $\tr_gg_0\leq \frac{2n}{\delta}$ from (\ref{Qbound}), and on its complement we use $\tr_gg_0\leq \frac{1}{1-s}\tr_{\hat{g}_w}g_0$. So by (\ref{nosingular}) we get
$$ \int w\,\tr_gg_0\leq \frac{n}{1-s}+\frac{4n}{s^2}\,\frac{\rho (t)}{\delta} . $$
Since $\frac{\rho (t)}{\delta}=o(1)$, by letting $\epsilon \rightarrow 0$ first and then $s\rightarrow 0$, we get (\ref{inverse}) for $g_{\epsilon}$.

\vsv

{\em Step 4: the derivative of $\hat{v}_w$.} Assume that ${\mathcal M}_w(\log w)\leq 0$. Let $g_j$ be the sequence that we just obtained and let $v_j$ be the corresponding functions in (\ref{v}). By (\ref{grad1}) and (\ref{fixed}), the upper limit of $\int |\partial \sqrt{v_j}\,|^2_h$ is bounded by a constant independent of $w$. Since $\sqrt{v_j}$ converges to $\sqrt{\hat{v}_w}$ in $L^2$ by part (ii) of Lemma \ref{lemma10}, by the weak lower semicontinuity of the norm we get (\ref{root}).
\end{proof}

\section{The choice of the densities}\label{sec5}

By Proposition \ref{prop5}, if ${\mathcal M}_w(\log w)\leq 0$ then we have estimates which are independent of $w$. The main result of this section says that we can choose a sequence of such $w$, for which the functions $v$ converge to a positive constant:

\begin{proposition} \label{prop6}
There exist a sequence of smooth positive functions $w_j$ with $\int w_j=1$, a sequence of metrics $g_j\in {\mathcal H}$, and a constant $c_0$ with
\begin{equation} \label{c0}
\frac{1}{1+\Lambda_h}\leq c_0\leq 1,
\end{equation}
such that for the functions $S_j=1+\tr_hg_j$, $r_j=\log S_j$ and $v_j=\frac{4}{3}w_j\psi (r_j)/S_j$ the following hold:
\begin{enumerate}
\item $v_j\rightarrow c_0$ in $L^2$, while $\int |\partial \sqrt{v_j}\,|^2_h$ and $I_2(g_j,w_j)$ are uniformly bounded.
\item $\int |T(g_j)|^2_{g_j}\rightarrow 0$, and $\limsup_{j\rightarrow \infty}\int w_j\,\tr_{g_j}g_0\leq n$.
\end{enumerate}
\end{proposition}

In \cite[\S9]{CZ} the densities were obtained by solving an equation in finite-dimensional spaces. Here we use a different method, namely, a fixed point argument involving the heat semigroup of $L_h$.

\subsection{The heat semigroup of $L_h$}

By (\ref{Lself}), $-L_h$ is the nonnegative self-adjoint operator associated with the integral $\int |\partial f|^2_h$ and the volume form $\omega_h^n$. So on real functions it is a constant multiple of the Laplace-Beltrami operator of the Riemannian metric $h$. Let $e^{tL_h}$, $t\geq 0$, be its heat semigroup, namely, $e^{tL_h}f$ is the solution to the heat equation $\frac{\partial}{\partial t}u=L_hu$ with initial value $f$. Here we consider the heat equation for the {\em fixed} metric $h$, whereas in \S\ref{sec3} the heat operator is defined by the evolving metric $g(t)$. For $t>0$, $e^{tL_h}$ is given by a smooth, positive and symmetric heat kernel (\cite[\S 0]{Grig}). In particular, it maps $L^1$ continuously into $C^{\infty}$, and it preserves constants and integrals.

We will denote by $\| \cdot \|$ the $L^2$-norm. By the spectral decomposition of $L_h$ we have
\begin{eqnarray}
&& \| e^{tL_h}f-f\| \leq \sqrt{t}\,\| \partial f\| , \ \ \ \ \ \ \ \| \partial e^{tL_h}f\| \leq \| \partial f\| , \ \ \ \ \ \ \ \forall \ f\in W^{1,2}, \label{semi1} \\
&& -\int f\,L_h\big( e^{tL_h}f\big) = \| \partial e^{\frac{t}{2}L_h}f\|^2, \ \ \ \ \ \ \ \forall \ f\in L^2, \ t>0. \label{semi2}
\end{eqnarray}
Here the first inequality is due to the fact that $(1-e^{-t\lambda })^2\leq t\lambda$ for any $\lambda \geq 0$, and the last equality holds because $e^{tL_h}=e^{\frac{t}{2}L_h}e^{\frac{t}{2}L_h}$ and $e^{\frac{t}{2}L_h}$ is self-adjoint and commutes with $L_h$.

\subsection{A fixed point argument}

Let ${\mathcal W}$ be the set of all smooth positive functions $w$ on $M^n$ with $\int w=1$. Fix a constant $0<\tau <1$, which will go to zero later, and let $t=e^{-4/\tau}$. Consider the map ${\mathcal F}$ from ${\mathcal W}$ to itself given by
\begin{equation*}
{\mathcal F}(w) = \frac{e^{-y/\tau}}{\int e^{-y/\tau}}, \ \ \ \ \ \ y=e^{tL_h}\hat{v}_w .
\end{equation*}
We claim that ${\mathcal F}$ has a fixed point. Since $\hat{v}_w\geq 0$ and $\int \hat{v}_w\leq 1$, by the smoothness of the heat kernel, for each fixed $\tau$ the functions ${\mathcal F}(w)$ are bounded from below by a positive constant, and are bounded in any $C^m$ norm, both uniformly in $w\in {\mathcal W}$. Let ${\mathcal K}$ be the closed convex hull of the image of ${\mathcal F}$ in $C^{\infty}$. The functions in ${\mathcal K}$ satisfy the same bounds. So ${\mathcal K}$ is a compact convex subset of $C^{\infty}$ contained in ${\mathcal W}$, by the Arzel\`a-Ascoli theorem and a diagonal argument. By part (iii) of Lemma~\ref{lemma10} and the smoothing property of $e^{tL_h}$, ${\mathcal F}$ is continuous in the $C^{\infty}$ topology. Since ${\mathcal F}$ maps ${\mathcal K}$ into itself, the assertion follows from the Schauder-Tychonoff fixed point theorem \cite{Tychonoff}.

Now let $w$ be a fixed point of ${\mathcal F}$ and write $y=e^{tL_h}\hat{v}_w$ as above. Then
\begin{equation} \label{fixedpoint}
\log w=-\frac{y}{\tau}+\mbox{constant}.
\end{equation}
The reason for choosing the map ${\mathcal F}$ in this way is that the moment ${\mathcal M}_w(\log w)$ has the right sign. By (\ref{momentw}), (\ref{fixedpoint}) and (\ref{semi2}) we have
\begin{equation} \label{goodsign}
{\mathcal M}_w(\log w) = \frac{1}{\tau}\int \hat{v}_w\,L_h\big( e^{tL_h}\hat{v}_w\big) = -\frac{1}{\tau}\,\| \partial e^{\frac{t}{2}L_h}\hat{v}_w\|^2 \, \leq \, 0 .
\end{equation}
\subsection{The limit when $\tau \rightarrow 0$}

In this subsection, $C$ denotes constants which are independent of $\tau$. For $0<\tau <1$ let $w$ be the fixed point obtained above. We claim that
\begin{equation} \label{almostconst}
\Big\| \hat{v}_w-\int \hat{v}_w\Big\| \leq C\sqrt{\tau}, \ \ \ \ \ \ \ \ \int \hat{v}_w\geq \frac{1}{1+\Lambda_h}-C\sqrt{\tau} .
\end{equation}
First of all, since $y\geq 0$ and $\int y=\int \hat{v}_w\leq 1$, by Jensen's inequality we have $\int e^{-y/\tau}\geq e^{-1/\tau}$. So $w\leq e^{1/\tau}$, and hence $\hat{v}_w\leq e^{1/\tau}$. By (\ref{goodsign}) and Proposition \ref{prop5}, we have $\| \partial \sqrt{\hat{v}_w}\,\| \leq C$. Since $\partial \hat{v}_w=2\sqrt{\hat{v}_w}\,\partial \sqrt{\hat{v}_w}$, by (\ref{semi1}) and $t=e^{-4/\tau}$ we get
\begin{equation} \label{vy}
\| \partial \hat{v}_w\| \leq Ce^{\frac{1}{2\tau}}, \ \ \ \ \ \ \ \| y-\hat{v}_w\| \leq \sqrt{t}\,\| \partial \hat{v}_w\| \leq Ce^{-\frac{3}{2\tau}} .
\end{equation}
We choose $t$ so small in order to have $\|w\|\,\|y-\hat{v}_w\|\rightarrow 0$ as $\tau\rightarrow 0$.

On the other hand, Proposition \ref{prop5} also says that ${\mathcal M}_w(\log w)\geq -C$. So by (\ref{goodsign}) and (\ref{semi1}) we have
$$ \| \partial y\| \leq \| \partial e^{\frac{t}{2}L_h}\hat{v}_w\| \leq C\sqrt{\tau} . $$
By the Poincar\'e inequality, the $L^2$-norm of $y-\int y$ is at most $C\sqrt{\tau}$. Combining this with (\ref{vy}), we get the first inequality in (\ref{almostconst}).

To prove the second inequality in (\ref{almostconst}), note that by (\ref{fixedpoint}) the function $w$ is a {\em decreasing} function of $y$, so $(w(p)-w(q))(y(p)-y(q))\leq 0$ for any $p,q\in M^n$. Integrating it over $M\times M$, we get
$$ \int w\,y\leq \int w \int y = \int \hat{v}_w . $$
Also, by part (i) of Lemma \ref{lemma10} and the Cauchy-Schwarz inequality, we have
$$ 1=\Big( \int w\Big)^2\leq \int w\,\hat{v}_w \int \frac{w}{\hat{v}_w} \leq (1+\Lambda_h)\int w\,\hat{v}_w . $$
Since $\| w\| \leq (\max_M w)^{\frac{1}{2}}\leq e^{\frac{1}{2\tau}}$, by these two inequalities and (\ref{vy}) we get
$$ \int \hat{v}_w \geq \int w\,y \geq \int w\,\hat{v}_w-\| w\| \, \| y-\hat{v}_w\| \geq \frac{1}{1+\Lambda_h}-Ce^{-\frac{1}{\tau}} . $$
So the claim (\ref{almostconst}) is proved.

\subsection{The choice of the metrics}

\begin{proof}[{\bf Proof of Proposition \ref{prop6}.}]
Take a sequence of $\tau$ which goes to zero, and let $w_j$ be the corresponding fixed points. By (\ref{almostconst}) and $\int \hat{v}_{w_j}\leq 1$, after passing to a subsequence we may assume that $\hat{v}_{w_j}\rightarrow c_0$ in $L^2$, where $c_0$ is a constant satisfying (\ref{c0}).

For each $j$, we apply Proposition \ref{prop5} to the density $w_j$, and take $g_j\in {\mathcal H}$ to be an element in the resulting sequence which is sufficiently far out. Since ${\mathcal M}_{w_j}(\log w_j)\leq 0$, by (\ref{fixed}), (\ref{inverse}) and part (ii) of Lemma \ref{lemma10} we may assume that the following hold:
\begin{eqnarray*}
&& I_1(g_j,w_j)+I_2(g_j,w_j)\leq C, \ \ \ \ \ {\mathcal D}(g_j,w_j)\leq \frac{1}{2j}\min_Mw_j , \\
&& \| v_j-\hat{v}_{w_j}\| \leq \frac{1}{j}, \ \ \ \ \ \int w_j\,\tr_{g_j}g_0\leq n+\frac{1}{j} .
\end{eqnarray*}
Here $C$ is independent of $j$. Thus $v_j\rightarrow c_0$ in $L^2$, and by (\ref{grad1}) the integrals of $|\partial \sqrt{v_j}\,|^2_h$ are uniformly bounded. Also, since $\frac{1}{2}\int w_j|T(g_j)|^2_{g_j}\leq {\mathcal D}(g_j,w_j)$ and $w_j\geq \min_Mw_j$, we have $\int |T(g_j)|^2_{g_j}\leq \frac{1}{j}$. This completes the proof of the proposition.
\end{proof}

Note that we do not claim any convergence for the densities $w_j$ themselves, nor any uniform bound on their derivatives.

\section{The K\"ahler current and the proof of Theorem \ref{thm1}}\label{sec6}

In this section we complete the proof of Theorem \ref{thm1}. Here a real $(n-1,n-1)$-form $\Psi$ is said to be {\em nonnegative}, if $\beta \wedge \Psi \geq 0$ for any semi-positive $(1,1)$-form $\beta$. We will first construct a closed positive $(1,1)$-current with a lower bound against one given form $\Psi$. Then we vary $\Psi$ and use a convexity argument.

\subsection{The truncated metrics}

Let $w_j$, $g_j$ and $c_0$ be as in Proposition \ref{prop6}, and write $S_j$, $r_j$, $v_j$ as before. We will use two cut-off functions. The first one is to stay on the set where $v_j$ is bounded from below, and the second one is to keep $S_j$ bounded. Let $\chi_1$, $\chi_2$ be smooth functions on $[0,\infty )$ with values in $[0,1]$, such that
$$ \chi_1(x)=\left\{ \begin{array}{ll} 0, & x\leq \frac{1}{2}c_0, \\ 1, & x\geq \frac{3}{4}c_0, \end{array} \right. \ \ \ \ \ \ \ \ \chi_2(x)=\left\{ \begin{array}{ll} 1, & x\leq 1, \\ 0, & x\geq 2 . \end{array} \right. $$
For each integer $N\geq 1$, consider the semi-positive $(1,1)$-form
\begin{equation*}
P_{j,N} = \chi_{j,N} \,\omega_{g_j} , \ \ \ \ \ \ \chi_{j,N}=\chi_1(v_j)\,\chi_2\Big( \frac{\log (1+r_j)}{N}\Big) .
\end{equation*}

\begin{lemma} \label{lemma12}
There exists a constant $C$ independent of $N$ such that for any $N\geq 1$ it holds that
\begin{equation*}
\limsup_{j\rightarrow \infty} \int |\partial P_{j,N}|_h \leq \frac{C}{N} .
\end{equation*}
\end{lemma}

\begin{proof}
There are three terms in $\partial P_{j,N}$, with the derivative falling on $\omega_{g_j}$, on $\chi_1$, or on $\chi_2$. We will see that the first two go to zero as $j\rightarrow \infty$ for each fixed $N$, while the third one is bounded by $\frac{C}{N}$.

Fix $N$. On the support of $\chi_2$, we have $\log (1+r_j)\leq 2N$, so $S_j$ is bounded by a constant $C_N$, and $g_j\leq C_Nh$. For the first term, by (\ref{Tlower}) we have $|\partial \omega_{g_j}|^2_{g_j}=\frac{1}{2}|T(g_j)|^2_{g_j}$, so its integral is at most
$$ C_N^{3/2}\int |\partial \omega_{g_j}|_{g_j} \leq C_N^{3/2}\Big( \int |T(g_j)|^2_{g_j}\Big)^{\frac{1}{2}}\longrightarrow 0 $$
by part (ii) of Proposition \ref{prop6}. For the second term, let $U_j=\{ \frac{1}{2}c_0\leq v_j\leq \frac{3}{4}c_0\}$. Since $v_j\rightarrow c_0$ in $L^2$, the measure of $U_j$ goes to zero. As $\partial v_j=2\sqrt{v_j}\,\partial \sqrt{v_j}$, by the Cauchy-Schwarz inequality the integral of this term is at most
$$ C_N'\int_{U_j}|\partial v_j|_h\leq 2C_N'\,\Big( \int |\partial \sqrt{v_j}\,|^2_h\Big)^{\frac{1}{2}}\Big( \int_{U_j}v_j\Big)^{\frac{1}{2}} \longrightarrow 0 $$
by part (i) of Proposition \ref{prop6}.

For the third term, we need a bound which does not involve $C_N$. For any $g\in {\mathcal H}$ and any $(1,0)$-form $\beta$, at each point we have
\begin{equation} \label{wedge}
|\beta \wedge \omega_g|^2_h\leq e_2(g)\, S\,|\beta|^2_g ,
\end{equation}
where $e_2(g)$ is given in (\ref{e2}). This is a consequence of \cite[(87)]{CZ}, and it can be seen as follows. Take an $h$-unitary frame under which $g$ is diagonal with eigenvalues $\lambda_1, \ldots ,\lambda_n$. Then the left hand side is $\sum_i|\beta_i|^2\sum_{k\neq i}\lambda_k^2$, while $|\beta|^2_g=\sum_i\frac{1}{\lambda_i}|\beta_i|^2$. So (\ref{wedge}) follows from
$$ \lambda_i\sum_{k\neq i}\lambda_k^2 \, \leq \, S\sum_{k\neq i}\lambda_i\lambda_k \, \leq \, S\,e_2(g) . $$

Now let $\beta =\frac{1}{1+r_j}\partial r_j$, which is the derivative of $\log (1+r_j)$. The third term is equal to $\frac{1}{N}\chi_1\chi_2'\,\beta \wedge \omega_{g_j}$, which is supported in $\{ v_j\geq \frac{1}{2}c_0\}$. On this set, by (\ref{v}) we have $w_j\geq \frac{3}{4}v_jS_j\geq \frac{3}{8}c_0S_j$. Since $\psi'(r_j)=\frac{1}{4(1+r_j)^2}$, we have
$$ \int_{\{ v_j\geq \frac{1}{2}c_0\} } S_j|\beta|^2_{g_j} = 4\int_{\{ v_j\geq \frac{1}{2}c_0\} } S_j\,\psi'(r_j)\,|\partial r_j|^2_{g_j} \leq \frac{32}{3c_0}\,I_2(g_j,w_j)\leq C . $$
So by (\ref{wedge}), the Cauchy-Schwarz inequality, and (\ref{e2}), the integral of the third term is at most
$$ \frac{C}{N}\Big( \int e_2(g_j)\Big)^{\frac{1}{2}}\Big( \int_{\{ v_j\geq \frac{1}{2}c_0\} }S_j|\beta|^2_{g_j} \Big)^{\frac{1}{2}}\leq \frac{C}{N}, $$
where the constants are independent of $j$ and $N$. This completes the proof of the lemma.
\end{proof}

\subsection{The lower bound against one form}

\begin{proposition} \label{prop7}
Let $\Psi$ be a smooth nonnegative real $(n-1,n-1)$-form on $M^n$ satisfying
\begin{equation} \label{testvolume}
\omega_0\wedge \Psi =\omega_h^n .
\end{equation}
Then there exists a closed positive $(1,1)$-current $P$ on $M^n$ such that
\begin{equation} \label{onetest}
\int_MP\wedge \Psi \geq \frac{1}{n(1+\Lambda_h)} .
\end{equation}
Moreover, $P$ is the weak limit of a sequence $\chi_l\,\omega_{g_l}$, where $g_l\in {\mathcal H}$ and $\chi_l$ are smooth functions with $0\leq \chi_l\leq 1$.
\end{proposition}

\begin{proof}
By Lemma \ref{lemma12}, we can choose $j(1)<j(2)<\cdots$ with $j(N)\geq N$, such that
$$ \int |\partial P_{j(N),N}|_h\leq \frac{C+1}{N} . $$
Since $P_{j,N}$ is real, the same estimate holds for $\dbar P_{j(N),N}$. By (\ref{tracemass}) and $0\leq \chi_{j,N}\leq 1$ we have
$$ \int_MP_{j,N}\wedge \omega_h^{n-1}\leq \int_M\omega_{g_j}\wedge \omega_h^{n-1}\leq \frac{1}{n}\Lambda_h . $$
So the masses of $P_{j(N),N}$ are bounded, and a subsequence of $P_{j(N),N}$ converges weakly to a positive $(1,1)$-current $P$ as $N\rightarrow \infty$. The above estimate on the derivatives gives $dP=0$. It remains to prove (\ref{onetest}).

Write $j=j(N)$ and $\chi =\chi_{j(N),N}$. First we claim that $\chi \rightarrow 1$ in measure as $N\rightarrow \infty$. For $\chi_1(v_j)$ this is because $v_j\rightarrow c_0$ in $L^2$. For the other factor, note that $\log (1+r_j)>N$ means $S_j>\exp (e^N-1)$. Since $\int S_j\leq 1+\Lambda_h$, the measure of the set of such points is at most $(1+\Lambda_h)\exp (1-e^N)$, which goes to zero. So the claim holds. Since $0\leq \chi \leq 1$, we have
$$ \int |\chi v_j-c_0| \leq \int |v_j-c_0| + c_0\int (1-\chi ) \longrightarrow 0 . $$
As $|\sqrt{x}-\sqrt{y}\,|^2\leq |x-y|$ for any $x,y\geq 0$, we get $\sqrt{\chi v_j}\rightarrow \sqrt{c_0}$ in $L^2$, hence in $L^1$.

At each point we have $\omega_0\leq (\tr_{g_j}g_0)\,\omega_{g_j}$. So by (\ref{testvolume}) we get
$$ P_{j,N}\wedge \Psi = \chi \,\omega_{g_j}\wedge \Psi \geq \frac{\chi}{\tr_{g_j}g_0}\,\omega_0\wedge \Psi = \frac{\chi}{\tr_{g_j}g_0}\,\omega_h^n . $$
By the Cauchy-Schwarz inequality, $v_j\leq w_j$, and part (ii) of Proposition \ref{prop6}, we have
$$ \Big( \int \sqrt{\chi v_j}\Big)^2 \leq \int \frac{\chi}{\tr_{g_j}g_0}\,\int v_j\,\tr_{g_j}g_0 \leq \Big( \int_MP_{j,N}\wedge \Psi \Big) \big( n+o(1)\big) . $$
Let $N\rightarrow \infty$. The left hand side goes to $c_0$, so we get $\int_MP\wedge \Psi \geq \frac{c_0}{n}$, and (\ref{onetest}) follows from (\ref{c0}).
\end{proof}

We would like to point out that only the weak convergence of the truncated metrics is used here. We do not know whether $g_j$ converges almost everywhere.

\subsection{A K\"ahler current with controlled mass}

\begin{proposition} \label{prop8}
There exists a closed positive $(1,1)$-current $P$ on $M^n$ such that $P\geq \frac{1}{n}\omega_0$ as currents, and $\int_MP\wedge \omega_h^{n-1}\leq \frac{1}{n}\Lambda_h$.
\end{proposition}

Note that we do not claim that $P$ represents the Aeppli class of $\omega_0$ or any multiple of it.

\begin{proof}
Let ${\mathcal P}$ be the set of all closed positive $(1,1)$-currents $P$ on $M^n$ with $\int_MP\wedge \omega_h^{n-1}\leq \frac{1}{n}\Lambda_h$. It is a convex set, and is compact in the weak topology, as the masses are uniformly bounded. We keep ${\mathcal P}$ fixed throughout the proof. In particular, the mass in its definition is always measured with respect to the original metric $h$.

\vsv

{\em Step 1: one form $\Psi$.} We claim that for any smooth nonnegative real $(n-1,n-1)$-form $\Psi$ on $M^n$ it holds that
\begin{equation} \label{alltests}
\sup_{P\in {\mathcal P}} \int_M\Big( P-\frac{1}{n}\omega_0\Big) \wedge \Psi \geq 0 .
\end{equation}
First assume that $\Psi$ is strictly positive. By scaling we may assume that $\int_M\omega_0\wedge \Psi=1$. Let $k$ be the metric conformal to $h$ with $\omega_k^n=\omega_0\wedge \Psi$. Then $\int_M\omega_k^n=1$ and $\Lambda_k<\infty$. The number $\Lambda_k$ may depend on $\Psi$.

If we applied Proposition \ref{prop7} directly to $g_0$, $k$ and $\Psi$, we would get the lower bound $\frac{1}{n(1+\Lambda_k)}$, which is smaller than the constant $\frac{1}{n}$ that we need. The trick is to make $g_0$ small first. For any constant $s>0$, the metric $sg_0$ is also pluriclosed. When $g_0$ is replaced by $sg_0$, the set ${\mathcal H}$ is replaced by $\{ sg \mid g\in {\mathcal H}\}$, hence $\Lambda_k$ is replaced by $s\Lambda_k$. Since $(s\omega_0)\wedge (\frac{1}{s}\Psi )=\omega_k^n$, we can apply Proposition \ref{prop7} to the metrics $sg_0$, $k$ and the form $\frac{1}{s}\Psi$. This is allowed, since $sg_0$ is pluriclosed, $\int_M\omega_k^n=1$, and $s\Lambda_k<\infty$, which are all that we assumed on the two metrics. The resulting current is the weak limit of a sequence $\chi_l\,s\,\omega_{g_l}$, where $g_l\in {\mathcal H}$ and $0\leq \chi_l\leq 1$. Dividing it by $s$, we get a closed positive $(1,1)$-current $P_s$, which is the weak limit of $\chi_l\,\omega_{g_l}$, such that
$$ \int_MP_s\wedge \Psi \geq \frac{1}{n(1+s\Lambda_k)} . $$
Since $g_l\in {\mathcal H}$, by (\ref{tracemass}) the integral of $\chi_l\,\omega_{g_l}\wedge \omega_h^{n-1}$ is at most $\frac{1}{n}\Lambda_h$. So $P_s\in {\mathcal P}$ for any $s>0$. As $\int_M\omega_0\wedge \Psi=1$, by letting $s\rightarrow 0$ we get (\ref{alltests}).

In general, for any $\varepsilon >0$ we can apply the above to the strictly positive form $\Psi +\varepsilon \omega_h^{n-1}$. Since $\int_MP\wedge \omega_h^{n-1}\leq \frac{1}{n}\Lambda_h$ for all $P\in {\mathcal P}$, we see that the left hand side of (\ref{alltests}) is at least $-\frac{\varepsilon}{n}\Lambda_h$ for any $\varepsilon >0$. So (\ref{alltests}) holds.

\vsv

{\em Step 2: finitely many forms.} Let $\Psi_1, \ldots ,\Psi_m$ be smooth nonnegative real $(n-1,n-1)$-forms on $M^n$. We claim that there exists $P\in {\mathcal P}$ such that
$$ \int_M\Big( P-\frac{1}{n}\omega_0\Big) \wedge \Psi_i\geq 0, \ \ \ \ \ 1\leq i\leq m . $$
Let $E\subset {\mathbb R}^m$ be the set of all vectors whose $i$-th component is the above integral, where $P$ goes through ${\mathcal P}$. It is compact and convex. If the claim fails, then $E$ is disjoint from the closed convex cone $\{ x\in {\mathbb R}^m\mid x_i\geq 0, \ 1\leq i\leq m\}$. So there is a hyperplane which strictly separates them. Namely, there exists a vector $b\in {\mathbb R}^m$ such that the supremum of $\sum_ib_ix_i$ on $E$ is less than its infimum on the cone. Since the latter is finite, we must have $b_i\geq 0$ for each $i$, and the infimum is $0$. Therefore, for $\Psi =\sum_ib_i\Psi_i\geq 0$ the left hand side of (\ref{alltests}) is negative, a contradiction. So the claim is proved.

\vsv

{\em Step 3: all forms.} For each smooth nonnegative real $(n-1,n-1)$-form $\Psi$, the set
$$ {\mathcal P}_{\Psi}=\Big\{ P\in {\mathcal P} \ \Big| \ \int_M\Big( P-\frac{1}{n}\omega_0\Big) \wedge \Psi \geq 0 \Big\} $$
is closed in ${\mathcal P}$. By Step 2, any finitely many of these sets have non-empty intersection. Since ${\mathcal P}$ is compact, the intersection of all of them is non-empty. Any $P$ in this intersection satisfies $P\geq \frac{1}{n}\omega_0$.
\end{proof}

\medskip
\noindent{\bf Optimality under the mass bound.}
For each fixed $n\geq 2$, the coefficient $1/n$ in the lower bound of Proposition~\ref{prop8} is optimal if we keep the mass bound $\int_M P\wedge\omega_h^{n-1}\leq\Lambda_h/n$. We show this by varying $\omega_0$ on a fixed complex torus.

Let $M=(\mathbb C/(2\pi\mathbb Z+2\pi\sqrt{-1}\mathbb Z))^n$, write $z_j=x_j+\sqrt{-1}y_j$, and choose $b>0$ so that the flat metric with form $\omega_h=\sqrt{-1}\,b\sum_j dz_j\wedge d\bar z_j$ satisfies $\int_M\omega_h^n=1$. Write $dm=\omega_h^n$. For an integer $R\geq 5$, put
\[
 N_j=R^j,\qquad u_j=e^{\sqrt{-1}N_jx_j},\qquad
 q=1-\frac{3}{R-1}.
\]
Let $a$ be the real $1$-form with
\[
 a^{0,1}=2bq\sum_{i>j}\frac{u_i\overline{u_j}}{N_i}\,d\bar z_j,
 \qquad \omega_0=\omega_h+(da)^{1,1}.
\]
Write $u=(u_1,\ldots,u_n)^t$ and $\omega_0=\sqrt{-1}\,b\sum_{i,j}G_{i\bar j}\,dz_i\wedge d\bar z_j$. Since $\partial_j u_j=\frac{\sqrt{-1}}{2}N_j u_j$, direct differentiation gives
\[
 G=(1-q)I+q uu^*+D,\qquad
 D_{j\bar j}=-2q\sum_{i>j}\frac{N_j}{N_i}\,\re(u_i\overline{u_j}),
\]
where $D$ is diagonal and $u^*$ is the conjugate transpose of $u$. We have $\int_M D\,dm=0$ and $\|D\|_{\rm op}\leq 2q/(R-1)<1-q$. Thus $\omega_0$ is positive definite. It is pluriclosed, and $\Lambda_h=n$ by (\ref{tracemass}) and Stokes' theorem, since $\omega_h$ is closed and belongs to $\mathcal H$.

Suppose that a constant $c>0$ works for every $R$. For each $R$ choose a closed positive $(1,1)$-current $P$ with $P\geq c\omega_0$ and $\int_M P\wedge\omega_h^{n-1}\leq 1$. Represent $P$ by a Hermitian matrix of measures $A$, using the convention that a smooth form $\sqrt{-1}\,b\sum_{i,j}H_{i\bar j}\,dz_i\wedge d\bar z_j$ corresponds to $dA=H\,dm$. The mass bound then reads
\[
 \sum_i\int_M dA_{i\bar i}=n\int_M P\wedge\omega_h^{n-1}\leq n.
\]
For $i>j$, the equation $\dbar P=0$ gives $\partial_{\bar i}A_{i\bar j}=\partial_{\bar j}A_{i\bar i}$ in the sense of distributions. Testing against $\overline{u_i}u_j$ yields
\[
 \int_M\overline{u_i}u_j\,dA_{i\bar j}
 =-\frac{N_j}{N_i}\int_M\overline{u_i}u_j\,dA_{i\bar i}.
\]
The terms with $i<j$ are the conjugates of those with $i>j$. Since the diagonal measures are nonnegative and $\sum_{j<i}N_j/N_i\leq 1/(R-1)$, we obtain
\[
 \int_M u^*\,dA\,u
 \leq \sum_i\left(1+2\sum_{j<i}\frac{N_j}{N_i}\right)\int_M dA_{i\bar i}
 \leq n\left(1+\frac{2}{R-1}\right).
\]
On the other hand, testing $P\geq c\omega_0$ on the vector field with components $\overline{u_i}$ and using $|u_i|=1$ and $\int_M D\,dm=0$ gives
\[
 \int_M u^*\,dA\,u\geq c\int_M u^*Gu\,dm=cn\big(1+(n-1)q\big).
\]
Combining the two bounds and letting $R\to\infty$, we get $c\leq 1/n$ since $q\to 1$. This proves the asserted optimality.

\subsection{Completion of the proof}

\begin{proof}[{\bf Proof of Theorem \ref{thm1}.}]
By Lemma \ref{lemma3}, each of (ii) and (iii) implies (i). Conversely, assume that (i) holds. Then (ii) holds by Proposition \ref{prop3}. By Proposition \ref{prop8}, there is a closed positive $(1,1)$-current $P$ on $M^n$ with $P\geq \frac{1}{n}\omega_0$. Since $\omega_0$ is smooth and strictly positive, $P$ is a K\"ahler current. So by the theorem of Demailly and P\u{a}un \cite[Theorem 3.4]{DemP} we know that $M^n$ belongs to Fujiki's class ${\mathcal C}$, namely, it is bimeromorphic to a compact K\"ahler manifold. On the other hand, $g_0$ is a pluriclosed metric on $M^n$. By the theorem of Chiose \cite[Theorem 2.2]{Chiose}, any compact complex manifold in class ${\mathcal C}$ which admits a pluriclosed metric is K\"ahlerian. So $M^n$ admits a K\"ahler metric, and (iii) holds. This completes the proof of Theorem \ref{thm1}.
\end{proof}

\section{Hermitian-symplectic metrics}\label{sec7}

In this section we prove Corollary \ref{cor2}. The only thing that we need to check is condition (ii) in Theorem \ref{thm1}.

\begin{proof}[{\bf Proof of Corollary \ref{cor2}.}]
Let $M^n$ be a compact complex manifold with a Hermitian-symplectic metric $g_0$. By definition, there exists a global $(2,0)$-form $\alpha_0$ on $M^n$ such that $\Omega_0=\alpha_0+\omega_0+\overline{\alpha_0}$ is closed, where $\omega_0$ is the K\"ahler form of $g_0$. As $M^n$ is K\"ahlerian if and only if each of its connected components is, we may assume that $M^n$ is connected. Also, we may assume that $n\geq 2$, since any metric is K\"ahler when $n=1$. As we have seen in \S\ref{intro}, the metric $g_0$ is pluriclosed, so Theorem \ref{thm1} can be applied.

Let $g\in {\mathcal H}$. Then there is a smooth real $1$-form $a$ on $M^n$ such that $\omega_g=\omega_0+(da)^{1,1}$. The $2$-form $\Omega =\Omega_0+da$ is real and closed, and its $(1,1)$-part is $\omega_g$. So if we denote by $\alpha$ the $(2,0)$-part of $\Omega$, then $\Omega =\alpha +\omega_g+\overline{\alpha}$. Expanding $\Omega^n$ and noting that only the terms of bidegree $(n,n)$ can be nonzero, we get
\begin{equation} \label{top}
\Omega^n = \sum_{0\leq k\leq \frac{n}{2}} \frac{n!}{(k!)^2(n-2k)!}\, \omega_g^{n-2k}\wedge \alpha^k\wedge \overline{\alpha}^k \, \geq \, \omega_g^n .
\end{equation}
Here we used the fact that $\omega_g^{n-2k}\wedge \alpha^k\wedge \overline{\alpha}^k\geq 0$ for each $k$, as $\alpha^k$ is a form of type $(2k,0)$ and $(\sqrt{-1})^{(2k)^2}=1$. By Stokes' theorem, we have
$$ \int_M\omega_g^n \leq \int_M\Omega^n = \int_M(\Omega_0+da)^n = \int_M\Omega_0^n . $$
The right hand side is independent of $g$. Hence $V<\infty$, and condition (ii) in Theorem \ref{thm1} is satisfied. Therefore $M^n$ admits a K\"ahler metric. This completes the proof of Corollary \ref{cor2}.
\end{proof}

We end this article with a remark on the Hermitian-symplectic case, in which a part of the proof of Theorem \ref{thm1} can be simplified.

\begin{remark} \label{remark2}
When $g_0$ is Hermitian-symplectic, by (\ref{top}) we know from the beginning that $V<\infty$, hence (\ref{e2}) and $\Lambda_h<\infty$ by Lemma \ref{lemma3}. So we do not need Proposition \ref{prop3}, as long as we can prove the last statement in Lemma \ref{lemma8}, namely, $\hat{g}_{w'}\rightarrow \hat{g}_w$ in measure when $w'\rightarrow w$ smoothly. This can be seen as follows. Let $w_l$ be a sequence of smooth positive functions which converges to $w$ smoothly, with $\int w_l=\int w=1$. Write $\mu_l=w_l\,\omega_h^n$ and $\mu =w\,\omega_h^n$. By Lemma \ref{lemma4}, for each $l$ we can choose $g_l\in {\mathcal H}$ with $E_{\mu_l}(g_l)\geq \sup E_{\mu_l}-\frac{1}{l}$, such that $|g_l-\hat{g}_{w_l}|_h\leq \frac{1}{l}$ outside of a set with measure at most $\frac{1}{l}$. Let $f_l=\log (\omega_{g_l}^n/\omega_h^n)$. We have $f_l\leq n\log (1+\tr_hg_l)$, so the integral of the positive part of $f_l$ is at most $n(1+\Lambda_h)$. Since $E_{\mu_l}(g_l)\geq E_{\mu_l}(g_0)-1$ and $w_l$ are uniformly bounded from above and below by positive constants, the integral of $|f_l|$ is bounded as well. Therefore $E_{\mu_l}(g_l)-E_{\mu}(g_l)\rightarrow 0$, and the upper limit of $\sup E_{\mu_l}$ is at most $\sup E_{\mu}$. On the other hand, for any fixed $g\in {\mathcal H}$ we have $E_{\mu_l}(g)\rightarrow E_{\mu}(g)$, so the lower limit of $\sup E_{\mu_l}$ is at least $\sup E_{\mu}$. This means that $\{ g_l\}$ is a maximizing sequence for $E_{\mu}$. So both $g_l$ and $\hat{g}_{w_l}$ converge to $\hat{g}_w$ in measure by Lemma \ref{lemma4}.

Thus in this case, one can go directly from Lemma \ref{lemma6} to \S\ref{sec4}. Note that the short-time estimate in Proposition \ref{prop1} and the vanishing of the singular part in Proposition \ref{prop2} are still needed.
\end{remark}

\vs

\end{document}